\documentclass[11pt]{article}
\usepackage[a4paper,margin=27mm]{geometry}
\usepackage{amsthm,amsmath,amsfonts,amssymb,mathtools}
\usepackage{booktabs,array}
\usepackage[numbers,sort&compress]{natbib}
\usepackage[hidelinks]{hyperref}
\theoremstyle{plain}
\newtheorem{theorem}{Theorem}[section]
\newtheorem{lemma}[theorem]{Lemma}
\newtheorem{proposition}[theorem]{Proposition}
\newtheorem{corollary}[theorem]{Corollary}

\theoremstyle{definition}
\newtheorem{remark}[theorem]{Remark}
\numberwithin{equation}{section}
\DeclareMathOperator{\Var}{Var}
\newcommand{\PP}{\mathbb P}
\newcommand{\EE}{\mathbb E}
\newcommand{\NN}{\mathbb N}

\newcommand{\TV}{\mathrm{TV}}
\newcommand{\E}{\mathbb E}
\newcommand{\Pp}{\mathbb P}
\newcommand{\Pois}{\operatorname{Poisson}}
\newcommand{\calC}{\mathcal C}
\title{Condensation criteria and fluctuation laws for zero-range measures with vanishing rates}
\author{Sunghoon Kim\\[3pt]\small Department of Mathematics, The Catholic University of Korea\\\small\texttt{math.s.kim@catholic.ac.kr}}
\date{}
\begin{document}
\maketitle
\begin{abstract}
We study condensation for the canonical zero-range measure when the jump rates form a fixed positive, nonincreasing sequence tending to zero.
At any fixed positive density, a single site carries all but a vanishing fraction of the mass if and only if a mass-weighted convolution of the one-site weights tends to zero.
We construct a rate for which every fixed macroscopic fragmentation test holds, yet the largest site is sublinear along a subsequence.
A second fixed nonincreasing rate yields more than one macroscopic site with positive probability along a subsequence and an explicit limit law for their sizes.
For the mass outside the largest site, we give discrete conditions for a product approximation, a moving Poisson law and a uniform local limit.
A regularly varying example with two separated bands of residual mass shows why further assumptions are needed for these fluctuation results.
\end{abstract}


\section{Introduction}
We consider the canonical zero-range measure for one fixed sequence $(g_j)_{j\ge1}$ of positive, nonincreasing jump rates such that $g_1=1$ and $g_j\to0$.
Put $w_0=1$ and $w_k=\prod_{j=1}^k g_j^{-1}$.
For $L$ sites and $m$ particles the canonical measure is
\[
 \PP_{L,m}(\eta)=Z_{L,m}^{-1}\prod_{i=1}^Lw_{\eta_i},
 \qquad
 Z_{L,m}=\sum_{\eta\in\NN_0^L:\,\sum_i\eta_i=m}\prod_iw_{\eta_i}.
\]
Write $M=M_{L,m}$ and $M^{(2)}=M_{L,m}^{(2)}$ for the largest and second largest occupancies, with ties counted, and set $R=R_{L,m}=m-M$.
The thermodynamic limit is $m=m_L$ with $m_L/L\to\rho\in(0,\infty)$.
Deleting the first maximal coordinate and retaining the order of the others defines the residual vector $\xi^{(L,m)}$.
We use probabilistic total variation, $d_{\TV}(\nu,\nu')=\sup_B|\nu(B)-\nu'(B)|$.

Our first question is when the largest site contains all but a vanishing fraction of the mass.
More precisely, we show that, for any fixed $\rho>0$ and any full sequence $m_L/L\to\rho$, convergence of $M/m_L$ to one in probability is equivalent to
\[
 \chi_k=\sum_{1\le j\le k/2}j\frac{w_jw_{k-j}}{w_k}\longrightarrow0
 \qquad\text{as }k\to\infty.
\]
We prove the two implications by moving particles between the largest site and another site.
The factor $j$ is the amount by which such a move changes the mass outside the largest site.
For the event $R=0$, we count the moves without this factor and obtain a condition that reduces to $kg_k\to0$.

Janson \cite[Problem~19.43]{Janson2012} asked whether $w_{k+1}/w_k\to\infty$ forces the largest site to contain almost all the mass and the next largest to be sublinear.
Jeon's earlier fixed-rate example \cite[(4.3) and Theorem~4.3]{Jeon2010} already shows failure of the first conclusion, and the second fails as well by the estimate given in Section~\ref{sec:multiple-macro}.
The rate in that example is not nonincreasing.
Here we consider the additional restriction of a nonincreasing rate, or equivalently log-convex weights.
In Theorem~\ref{frag:thm:counterexample}, every test that splits the mass into a fixed number of macroscopic pieces tends to zero, but no site is macroscopic along one subsequence.
The second largest site is still sublinear in this example.
In Theorem~\ref{thm:plateau-rank}, a different rate yields several macroscopic sites, with an explicit law for the number and the proportions of these sites.
Neither example asserts that the largest site is sublinear along the full sequence.

The event $R=0$ is the perfect condensation of Jeon and March, as recalled in \cite[Theorem~1.4]{Jeon2010}.
Their criterion at density one combines tightness of the residual with $ng(n)\to0$.
Jeon \cite[Theorem~3.1 and Corollary~3.1]{Jeon2010} gives two sufficient bounds on the logarithmic rate averages for the tightness step.
In our nonincreasing class no separate tightness or logarithmic gap assumption is needed; see Theorem~\ref{crit:perfect} and Corollary~\ref{crit:perfect-rate}.
Rafferty, Chleboun and Grosskinsky \cite[Proposition~2.3]{RCG2018} use an unweighted convolution for a fixed number of sites at positive critical fugacity.
Here the generating function has radius zero, and the numbers of sites and particles tend to infinity together.

We next ask how the remaining mass fluctuates once it is known that one site contains almost all the particles.
Armend\'ariz and Loulakis \cite{AL2009} obtain a total variation description of the supercritical background when the critical product law exists; see also \cite{AGL2013} for critical condensation and centring corrections.
Our background is instead a truncated product law with a fugacity that tends to zero.
For smooth elastic rates, the discrete estimates below do not require the extra condition $r(x)\sqrt{\log x}-\log\log x\to\infty$ used in \cite[Theorem~4]{JMP2000}.
At density one, Corollary~\ref{cor:naive} gives the exact condition under which their leading-order centre has a standard Gaussian limit.
For factorial weights, Janson, Jonsson and Stef\'ansson \cite[Theorems~2.5--2.6 and Remark~2.7]{JJS2011} obtain Poisson approximations, including a joint total variation approximation, for occupancy counts.
Theorem~\ref{thm:full-residual-histogram} treats the entire residual histogram in the elastic class.
The size-dependent perturbations in \cite{JG2024,BCGJ2026} concern a different setting from our single fixed rate.

We first prove the two condensation criteria and give the examples that separate them from macroscopic fragmentation tests.
Section~4 shows that even regular variation does not fix the fluctuation law.
We then prove the product and local limit estimates and use them to examine centring and the location of the modes.

\section{An exact criterion for macroscopic condensation}
\subsection{Statement}
Let \(g_j>0\) be nonincreasing, with \(g_1=1\) and \(g_j\to0\).
Put
\[
 w_0=1,\qquad w_k=\prod_{j=1}^k g_j^{-1}.
\]
For \(L,m\ge1\), define
\[
 Z_{L,m}
 =
 \sum_{\substack{\eta\in\NN_0^L\\\sum_i\eta_i=m}}
 \prod_{i=1}^Lw_{\eta_i},
 \qquad
 \PP_{L,m}(\eta)=Z_{L,m}^{-1}\prod_{i=1}^Lw_{\eta_i}.
\]
Let \(M=\max_i\eta_i\) and \(R=m-M\).
For \(k\ge2\), set
\begin{equation}\label{crit:eq:chi}
 \chi_k
 =
 \sum_{j=1}^{\lfloor k/2\rfloor}
 j\,\frac{w_jw_{k-j}}{w_k},
 \qquad \chi_0=\chi_1=0.
\end{equation}
Thus the summand includes the mass of the smaller fragment, not just the relative weight of a split.

\begin{theorem}\label{crit:thm:criterion}
The following statements are equivalent.
\begin{enumerate}
\item
\(\chi_k\to0\) as \(k\to\infty\).
\item
For every \(\rho\in(0,\infty)\) and every integer sequence \(m_L\) with \(m_L/L\to\rho\),
\[
 \frac{M}{m_L}\longrightarrow1
 \quad\hbox{in probability under }\PP_{L,m_L}.
\]
\item
For some \(\rho\in(0,\infty)\) and some integer sequence \(m_L\), indexed by every sufficiently large integer \(L\), with \(m_L/L\to\rho\), the preceding condensation holds.
\end{enumerate}
In the second and third statements, convergence in probability is equivalent to convergence in \(L^1\).
In particular, condensation at density one for all system sizes is equivalent to condensation at every fixed positive density.
\end{theorem}

The criterion involves only the deterministic rate sequence and its two-fold weight ratios.
It does not involve canonical partition functions or an assumed limit law.
The requirement \(\chi_k\to0\) is a limit along all integer \(k\).
Checking this limit on a prescribed sparse subsequence does not suffice to infer condensation along the full sequence.

\subsection{Two weighted operations}

For \(1\le j\le k\), write
\[
 r_k(j)=\frac{w_jw_{k-j}}{w_k}.
\]
Monotonicity of the rates has two useful consequences.
For fixed \(j\), \(r_k(j)\) is nonincreasing in \(k\ge j\), because
\begin{equation}\label{crit:eq:mass-monotone}
 r_k(j)=w_j\prod_{i=k-j+1}^k g_i.
\end{equation}
For fixed \(k\), \(r_k(j)\) is nonincreasing for \(1\le j\le\lfloor k/2\rfloor\), because
\begin{equation}\label{crit:eq:split-monotone}
 \frac{r_k(j+1)}{r_k(j)}
 =
 \frac{g_{k-j}}{g_{j+1}}\le1
 \quad\hbox{when }j+1\le k-j.
\end{equation}

\begin{proposition}[Weighted merge bound]\label{crit:prop:merge}
For every \(L,m\ge1\),
\begin{equation}\label{crit:eq:merge}
 \EE_{L,m}R\le(L-1)\EE_{L,m}\chi_M.
\end{equation}
\end{proposition}

\begin{proof}
For each configuration \(\eta\), choose its first site attaining the maximum \(K\).
For every other occupied site, with occupancy \(j\), merge all its particles into the selected maximal site and empty that other site.
Weight this operation by \(j\).
The sum of these operation weights for the original configuration is exactly \(R(\eta)\).

The resulting configuration \(\eta'\) has a strictly unique maximal site with occupancy \(G=K+j\).
Since \(j\le K\), one has \(1\le j\le G/2\).
Writing \(W(\eta)=\prod_iw_{\eta_i}\), the exact weight ratio is
\[
 W(\eta)=W(\eta')\,\frac{w_jw_{G-j}}{w_G}
       =W(\eta')\,r_G(j).
\]
To reverse the operation from \(\eta'\), one chooses an empty site and the integer \(j\).
There are at most \(L-1\) choices of that site.
The additional restrictions that \(G-j\) was maximal, and that the tie-breaking rule selected it, can only reduce the number of eligible reverse operations.
Consequently, the total weighted contribution of preimages of \(\eta'\) is at most
\[
 (L-1)W(\eta')\sum_{j=1}^{\lfloor G/2\rfloor}j r_G(j)
 =
 (L-1)W(\eta')\chi_G.
\]
Summing over \(\eta'\) and dividing by \(Z_{L,m}\) proves \eqref{crit:eq:merge}.
\end{proof}

\begin{proposition}[Weighted split bound]\label{crit:prop:split}
Fix \(0<\varepsilon<1/4\), let \(h=\lfloor m/4\rfloor\), and suppose that \(L-1-\varepsilon m>0\).
Then
\begin{equation}\label{crit:eq:split}
 (L-1-\varepsilon m)
 \PP_{L,m}\{R\le\varepsilon m\}
 \sum_{j=1}^{h}j r_m(j)
 \le \EE_{L,m}R.
\end{equation}
For \(m\ge4\),
\begin{equation}\label{crit:eq:quarter}
 \chi_m\le6\sum_{j=1}^{\lfloor m/4\rfloor}j r_m(j).
\end{equation}
\end{proposition}

\begin{proof}
Take an original configuration with \(R\le\varepsilon m\).
Its maximal site is unique and has occupancy \(K=m-R\).
There are at least \(L-1-R\ge L-1-\varepsilon m\) empty sites.
For an empty site and an integer \(1\le j\le h\), move \(j\) particles from the maximal site to that empty site.
Again weight the operation by \(j\).

The retained maximal site has occupancy
\[
 K-j\ge(3/4-\varepsilon)m.
\]
It remains strictly larger than every other site, since these have occupancies at most \(\max\{\varepsilon m,m/4\}\).
Hence the retained site is identifiable as the unique maximum of the resulting configuration.
Its weight relative to the original weight is
\[
 r_K(j)\ge r_m(j)
\]
by \eqref{crit:eq:mass-monotone}, because \(K\le m\).

Conversely, from a resulting configuration, each possible preimage is specified by one nonmaximal occupied site.
Its occupancy is the integer \(j\) used by that preimage.
Merging that site into the unique maximum recovers the entire original configuration.
Thus there is at most one preimage for each such site.
The sum of the operation weights \(j\) over all eligible preimages is at most the total nonmaximal mass of the resulting configuration, namely its residual \(R\).

Summing the resulting weights over all original configurations, empty sites and integers \(j\) gives a quantity bounded below by the left side of \eqref{crit:eq:split}, multiplied by \(Z_{L,m}\).
Summing instead over the resulting configurations bounds the same quantity above by \(Z_{L,m}\EE_{L,m}R\).
This proves \eqref{crit:eq:split}.

To prove \eqref{crit:eq:quarter}, write \(p=\lfloor m/2\rfloor\) and \(h=\lfloor m/4\rfloor\ge1\).
By \eqref{crit:eq:split-monotone},
\[
 \sum_{j=1}^{h}j r_m(j)
 \ge r_m(h)\frac{h(h+1)}2,
 \qquad
 \sum_{j=h+1}^{p}j r_m(j)
 \le r_m(h)\sum_{j=h+1}^{p}j.
\]
It follows that
\[
 \chi_m
 \le
 \frac{p(p+1)}{h(h+1)}
 \sum_{j=1}^{h}j r_m(j).
\]
Since \(p\le2h+1\), the displayed ratio is at most \(4+2/h\le6\).
\end{proof}

\subsection{Proof of the criterion}

\begin{lemma}\label{crit:lem:escape}
For every fixed \(K\) and every sequence \(m/L\to\rho\in(0,\infty)\),
\[
 \PP_{L,m}\{M\le K\}\longrightarrow0.
\]
\end{lemma}

\begin{proof}
The \(L\) completely condensed configurations give \(Z_{L,m}\ge Lw_m\).
Dropping the total-mass constraint in the numerator gives
\begin{equation}\label{crit:eq:escape}
 \PP_{L,m}\{M\le K\}
 \le
 \frac{\left(\sum_{j=0}^{K}w_j\right)^L}{Lw_m}.
\end{equation}
Since \(-\log g_j\to\infty\),
\[
 \frac{\log w_m}{m}
 =
 \frac1m\sum_{j=1}^m(-\log g_j)\longrightarrow\infty.
\]
As \(L/m\) stays bounded, the right side of \eqref{crit:eq:escape} tends to zero.
\end{proof}

\begin{proof}[Proof of Theorem~\ref{crit:thm:criterion}]
Suppose first that \(\chi_k\to0\).
This sequence is bounded, and Lemma~\ref{crit:lem:escape} gives \(M\to\infty\) in probability.
Consequently,
\[
 \EE_{L,m}\chi_M\longrightarrow0.
\]
More explicitly, for any fixed cutoff \(K\),
\[
 \EE\chi_M
 \le
 \max_{0\le j<K}\chi_j\,\PP(M<K)
 +
 \sup_{j\ge K}\chi_j,
\]
and one first lets \(m,L\to\infty\), then \(K\to\infty\).
Proposition~\ref{crit:prop:merge} yields
\[
 \frac{\EE R}{m}
 \le\frac{L-1}{m}\EE\chi_M\longrightarrow0.
\]
Thus the first statement implies the second.
The second plainly implies the third.

Now assume the third statement, and first work at its masses \(s=m_L\).
The random variable \(R/s\) belongs to \([0,1]\), so convergence in probability to zero gives \(\EE R/s\to0\).
Choose a fixed
\[
 0<\varepsilon<\min\{1/8,1/(4\rho)\}.
\]
Then
\[
 \PP(R\le\varepsilon s)\to1,
 \qquad
 L-1-\varepsilon s\asymp L\asymp s.
\]
Propositions~\ref{crit:prop:split} and \eqref{crit:eq:quarter} show that
\begin{equation}\label{crit:eq:along}
 \chi_{m_L}\longrightarrow0.
\end{equation}

We must still pass from the mass sequence \(m_L\) to all integers.
Given an arbitrary large integer \(m\), choose \(L=\lfloor m/(2\rho)\rfloor\) and put \(s=m_L\).
Then \(s/m\to1/2\); in particular \(m/3\le s\le2m/3\) for all sufficiently large \(m\).
Let \(t=\lfloor s/2\rfloor\).
For \(1\le j\le t\), \eqref{crit:eq:mass-monotone} gives \(r_m(j)\le r_s(j)\).
For \(t<j\le\lfloor m/2\rfloor\), both monotonicities give
\[
 r_m(j)\le r_m(t)\le r_s(t).
\]
Furthermore,
\[
 \chi_s\ge r_s(t)\frac{t(t+1)}2.
\]
Therefore
\[
 \chi_m
 \le
 \chi_s+\frac{m^2}{2}r_s(t)
 \le
 \left(1+\frac{m^2}{t(t+1)}\right)\chi_s
 \le C\chi_s.
\]
The final constant is independent of \(m\), because \(s\asymp m\).
Equation \eqref{crit:eq:along} now implies \(\chi_m\to0\) along all integers.
This proves the remaining implication.
The \(L^1\) equivalence follows throughout from \(0\le R/m\le1\).
\end{proof}

\subsection{Mesoscopic consequences and scope}

For every \(j\le m\), \eqref{crit:eq:mass-monotone} gives
\[
 r_m(j)=w_j\prod_{i=m-j+1}^{m}g_i\ge w_j g_m^j.
\]
It follows from the criterion that condensation forces
\begin{equation}\label{crit:eq:raw-moment}
 \sum_{j=1}^{\lfloor m/2\rfloor} j w_jg_m^j\longrightarrow0.
\end{equation}
In particular, for every cutoff \(h_m=o(m)\), the mean of the truncated law
\[
 \pi_{h_m,g_m}(j)
 =
 \frac{w_jg_m^j}{\sum_{i=0}^{h_m-1}w_ig_m^i}
 \mathbf1_{\{0\le j<h_m\}}
\]
tends to zero.
Write \(U_m=\sum_{1\le j\le\lfloor m/2\rfloor}j w_jg_m^j\).
The exact split weights give \(U_m\le\chi_m\) at a fixed mass.
Conversely, \(r_m(j)\) is nonincreasing for \(j\le\lfloor m/2\rfloor\), so for \(m\ge4\) the weighted sum up to \(\lfloor m/2\rfloor\) is at most six times the sum up to \(\lfloor m/4\rfloor\).
For the latter indices every factor in \eqref{crit:eq:mass-monotone} is at most \(g_{\lfloor m/2\rfloor}\).
It follows that
\[
 U_m\le\chi_m\le 6U_{\lfloor m/2\rfloor}.
\]
Thus \eqref{crit:eq:raw-moment} and \(\chi_m\to0\) are equivalent as global limits.

This weighted sum detects an accumulation over mesoscopic fragment sizes that no fixed number of macroscopic fragments can detect.
For example, on a block with
\[
 w_jb^j=\frac{A}{(j+1)^2},
\]
whenever \(j,m-j,m\) all belong to that block and \(K\le j\le m/4\), one has
\[
 j r_m(j)
 =
 A\frac{j(m+1)^2}{(j+1)^2(m-j+1)^2}
 \ge \frac{cA}{j}.
\]
Summing yields a contribution at least \(cA\log(m/K)\), up to harmless endpoint terms.
This explains the mesoscopic obstruction in the separate oscillating-block construction even when its midpoint and all fixed-fragment tests vanish.

The criterion concerns a single site containing a fraction $1-o_{\mathbb P}(1)$ of the mass.
It does not specify the distribution of the mass outside that site.
Section~4 gives a fixed regularly varying rate for which this residual mass concentrates in two widely separated bands.

\subsection{Perfect condensation}

Define the unweighted split sum
\[
 \zeta_m=\sum_{j=1}^{\lfloor m/2\rfloor}
       \frac{w_jw_{m-j}}{w_m},
 \qquad \zeta_0=\zeta_1=0.
\]
Perfect condensation means that all particles occupy one site with probability tending to one.

\begin{theorem}[Perfect condensation]\label{crit:perfect}
For the same fixed positive nonincreasing rate sequence \(g_j\to0\), the following are equivalent.
\begin{enumerate}
\item
\(m\zeta_m\to0\) as \(m\to\infty\).
\item
For every \(\rho\in(0,\infty)\) and every integer sequence \(m_L/L\to\rho\),
\[
 \PP_{L,m_L}(R=0)\longrightarrow1.
\]
\item
The preceding limit holds for some \(\rho\in(0,\infty)\) and some such sequence indexed by every sufficiently large integer \(L\).
\end{enumerate}
This is a criterion for the event \(R=0\), stronger than the macroscopic condition \(R/m\to0\).
\end{theorem}

\begin{proof}
Start with a completely condensed configuration and choose an empty site.
For each \(1\le j\le\lfloor m/2\rfloor\), move \(j\) particles from the occupied site to that empty site.
The relative weight of the resulting configuration is exactly
\[
 r_m(j)=\frac{w_jw_{m-j}}{w_m}.
\]
There are \(L-1\) choices of the empty site.
The original site is recoverable as the larger of the two occupied sites, except when the two occupancies are equal.
In that case there are two possible original sites.
Thus every resulting configuration has at most two preimages, and
\begin{equation}\label{crit:perfect-split}
 \PP_{L,m}(R>0)
 \ge
 \frac{L-1}{2}\PP_{L,m}(R=0)\,\zeta_m.
\end{equation}
If perfect condensation holds at a fixed positive density, this proves
\(m_L\zeta_{m_L}\to0\) along its mass sequence.

We record the passage to all masses explicitly.
Given an arbitrary large \(m\), put
\(L=\lfloor m/(2\rho)\rfloor\) and \(s=m_L\), so that \(s\asymp m\) and \(s<m\).
Let \(t=\lfloor s/2\rfloor\).
The two monotonicity properties of \(r_m(j)\) used in the macroscopic criterion give
\[
 \zeta_m
 \le
 \zeta_s+\frac m2 r_s(t),
 \qquad
 \zeta_s\ge t r_s(t).
\]
It follows that
\[
 m\zeta_m\le C s\zeta_s\longrightarrow0.
\]
This proves the necessary global limit, including the third-to-first implication.

Conversely, suppose that \(m\zeta_m\to0\) along all integer masses.
Since
\[
 \chi_m\le\frac m2\zeta_m\longrightarrow0,
\]
the macroscopic criterion already gives
\(\PP_{L,m}(M\ge m/2)\to1\) at every fixed positive density.

On each configuration with \(R>0\) and \(M\ge m/2\), choose the first site attaining the maximum.
For every other occupied site, including one tied for the maximum, consider the operation that merges its particles into the chosen site.
There is at least one such site.
Every resulting configuration has a strictly unique largest occupancy \(G\ge m/2\).
For a fixed target, reverse operations are specified by an empty site and an integer \(1\le j\le G/2\).
The original-to-target weight ratio is \(r_G(j)\).
The tie-breaking condition can only reduce the reverse count.
Consequently,
\begin{equation}\label{crit:perfect-merge}
 \PP_{L,m}(R>0,\ M\ge m/2)
 \le
 (L-1)\sup_{\lceil m/2\rceil\le G\le m}\zeta_G.
\end{equation}
The right side is at most
\[
 \frac{2(L-1)}m
 \sup_{G\ge\lceil m/2\rceil}G\zeta_G
 \longrightarrow0.
\]
Combining this with macroscopic condensation proves
\(\PP_{L,m}(R>0)\to0\).
The equivalence follows.
\end{proof}

\begin{corollary}[The equivalent rate condition]\label{crit:perfect-rate}
Under the same monotonicity assumptions, the equivalent conditions in Theorem~\ref{crit:perfect} are also equivalent to
\[
 mg_m\longrightarrow0
 \quad\hbox{along all integer }m.
\]
\end{corollary}

\begin{proof}
Necessity follows from \(\zeta_m\ge r_m(1)=g_m\).
For sufficiency, set \(h=\lfloor m/2\rfloor\) and \(v=g_h\).
For \(1\le j\le h\), monotonicity gives
\[
 r_m(j)\le w_jv^j.
\]
For \(j\ge2\), all factors \(v/g_i\), \(3\le i\le j\), are at most one, so
\[
 w_jv^j
 =
 w_2v^2\prod_{i=3}^j\frac{v}{g_i}
 \le w_2v^2.
\]
Therefore
\[
 \zeta_m\le v+h w_2v^2,
 \qquad
 m\zeta_m\le mv+mh w_2v^2\longrightarrow0,
\]
because \(h\asymp m\) and \(hg_h\to0\).
\end{proof}

\begin{remark}
The condition $mg_m\to0$ is a limit along all integer masses.
At density one, the necessity of this limit already follows from the criterion of Jeon and March recalled in \cite[Theorem~1.4]{Jeon2010}.
Jeon's sufficient conditions for tightness involve the logarithmic average
$A_n=n^{-1}\sum_{i=1}^n\log g(i)$, with $\exp(A_n)\le C_1/n$ and $\log g(n)-A_n\le -C_2$ for fixed $C_1,C_2>0$.
For a fixed nonincreasing rate the preceding corollary only requires $ng(n)\to0$; in particular it does not require the second of these bounds.
To see the distinction, take $N_0=1$, $N_1=2$, $N_{j+1}=N_j^2$ for $j\ge1$, and set $g(n)=N_j^{-2}$ on $N_{j-1}<n\le N_j$, with $g(1)=1$.
Then $ng(n)\to0$, whereas $0\le A_{N_j}-\log g(N_j)\le 2(N_{j-1}/N_j)\log N_j\to0$.
The restriction to nonincreasing rates is essential here: the perturbations in \cite[Section~4]{Jeon2010} need not preserve perfect condensation even when $ng(n)\to0$.
\end{remark}

\section{Macroscopic fragmentation tests are insufficient}
\subsection{Canonical measures and fragmentation costs}

Let \(g:\NN\to(0,\infty)\) be nonincreasing, with \(g(1)=1\) and \(g(j)\to0\).
Set
\[
 w_0=1,\qquad
 w_j=\prod_{i=1}^j g(i)^{-1}.
\]
For \(L,m\in\NN\), define
\[
 Z_{L,m}
 =
 \sum_{\substack{\eta\in\NN_0^L\\\sum_i\eta_i=m}}
 \prod_{i=1}^Lw_{\eta_i},
 \qquad
 \PP_{L,m}(\eta)
 =
 \frac{\prod_iw_{\eta_i}}{Z_{L,m}}.
\]
Write \(M(\eta)=\max_i\eta_i\).
The phrase single macroscopic condensation means
\[
 \frac{M}{m}\longrightarrow1
 \quad\hbox{in probability}
 \qquad\hbox{as}\qquad
 \frac mL\longrightarrow\rho\in(0,\infty).
\]
For a fixed integer \(q\ge2\) and \(0<\delta<1/q\), let
\[
 \calC_{q,\delta}(m)
 =
 \left\{
 (k_1,\ldots,k_q)\in\NN^q:
 \sum_{i=1}^q k_i=m,\quad
 k_i\ge\delta m\ \hbox{for all }i
 \right\}.
\]
Define the fragmentation sum
\begin{equation}\label{frag:eq:fragmentation}
 \mathfrak F_{q,\delta}(L,m)
 =
 L^{q-1}
 \sum_{\boldsymbol k\in\calC_{q,\delta}(m)}
 \frac{\prod_{i=1}^q w_{k_i}}{w_m}.
\end{equation}
The factor \(L^{q-1}\) measures the additional choices of sites after the location of an initial condensate has been fixed.
The composition sum also includes the choices of fragment sizes.

\begin{proposition}[Necessary fragmentation inequalities]\label{frag:prop:necessary}
Suppose that \(m/L\to\rho\in(0,\infty)\) and \(M/m\to1\) in probability.
Then, for every fixed \(q\ge2\) and \(0<\delta<1/q\),
\[
 \mathfrak F_{q,\delta}(L,m)\longrightarrow0.
\]
More precisely, choose
\[
 0<\varepsilon<\min\{\delta/3,1/4,1/(4\rho)\}.
\]
For all sufficiently large \(L,m\), with \((x)_r=x(x-1)\cdots(x-r+1)\),
\begin{equation}\label{frag:eq:injection}
 \PP_{L,m}\{M\le(1-\delta)m\}
 \ge
 \frac{(L-1-\varepsilon m)_{q-1}}{q!}
 \PP_{L,m}\{M\ge(1-\varepsilon)m\}
 \sum_{\boldsymbol k\in\calC_{q,\delta}(m)}
 \frac{\prod_{i=1}^q w_{k_i}}{w_m}.
\end{equation}
The real falling factorial on the right is positive for these sufficiently large sizes.
\end{proposition}

\begin{proof}
Take a configuration in
\[
 E_\varepsilon=\{M\ge(1-\varepsilon)m\}.
\]
Its maximal site is unique, and we denote its occupancy by \(K=m-R\).
Thus \(R\le\varepsilon m\).
At most \(R\) sites other than the maximal site are occupied.
Consequently, the number of empty sites is at least \(L-1-R\).

Choose an ordered list of \(q-1\) empty sites and a composition
\(\boldsymbol k\in\calC_{q,\delta}(m)\).
Replace the occupancy \(K\) at its original site by \(k_1-R\).
Put \(k_2,\ldots,k_q\), in that order, at the chosen empty sites.
All other occupancies remain unchanged.
The resulting \(q\) new occupancies exceed \(\varepsilon m\), since
\[
 k_1-R\ge(\delta-\varepsilon)m>\varepsilon m,
 \qquad
 k_i\ge\delta m>\varepsilon m\quad(i\ge2).
\]
Every other occupancy is at most \(R\le\varepsilon m\).
Hence these \(q\) sites can be identified from the resulting configuration.
Moreover, its maximal occupancy is at most
\[
 m-(q-1)\delta m\le(1-\delta)m.
\]

For any fixed resulting configuration, there are at most \(q!\) preimages of this construction.
Indeed, one first chooses which of its \(q\) distinguished sites retained the original maximal site, and then orders the other \(q-1\) sites.
After these choices, merging the distinguished occupancies and emptying the other distinguished sites recovers the original configuration.
The value of \(R\) and the reference composition are then determined.

Monotonicity of \(g\) gives
\begin{equation}\label{frag:eq:shift-ratio}
 \frac{w_{k_1-R}}{w_{m-R}}
 =
 \prod_{j=k_1-R+1}^{m-R}g(j)
 \ge
 \prod_{j=k_1+1}^{m}g(j)
 =
 \frac{w_{k_1}}{w_m}.
\end{equation}
Therefore the ratio of the resulting weight to the original weight is at least
\[
 \frac{\prod_{i=1}^q w_{k_i}}{w_m}.
\]
Summing over configurations, ordered empty sites and compositions, and using the multiplicity bound \(q!\), proves \eqref{frag:eq:injection}.
Since
\[
 \liminf\frac{(L-1-\varepsilon m)_{q-1}}{L^{q-1}}>0,
\]
the assumed condensation and the vanishing probability of
\(\{M\le(1-\delta)m\}\) imply the assertion.
\end{proof}

\subsection{A convenient global sufficient condition for all fragmentation tests}

The following elementary observation concerns the fragmentation tests, not condensation itself.
Set
\[
 c_n=\frac{w_{\lfloor n/2\rfloor}w_{\lceil n/2\rceil}}{w_n}.
\]

\begin{lemma}\label{frag:lem:balanced}
The sequence \(c_n\), \(n\ge2\), is nonincreasing.
If
\begin{equation}\label{frag:eq:midpoint}
 k^2\frac{w_k^2}{w_{2k}}\longrightarrow0,
\end{equation}
then every fragmentation sum in \eqref{frag:eq:fragmentation} tends to zero whenever \(m/L\to\rho\in(0,\infty)\).
\end{lemma}

\begin{proof}
Let \(A_j=-\log g(j)\), which is nondecreasing.
Writing \(B_n=-\log c_n\), we have
\[
 B_{2\ell+1}-B_{2\ell}=A_{2\ell+1}-A_{\ell+1}\ge0,
\]
and
\[
 B_{2\ell+2}-B_{2\ell+1}=A_{2\ell+2}-A_{\ell+1}\ge0.
\]
This proves the first assertion.

For integers \(b\ge a\ge1\), monotonicity of \(g\) also gives
\begin{equation}\label{frag:eq:unbalanced}
 \frac{w_aw_b}{w_{a+b}}
 =
 w_a\prod_{j=b+1}^{a+b}g(j)
 \le
 w_a\prod_{j=a+1}^{2a}g(j)
 =
 \frac{w_a^2}{w_{2a}}.
\end{equation}
For a composition in \(\calC_{q,\delta}(m)\), start with a largest part and merge the remaining parts into it one at a time.
At every step, the smaller part is at least \(\delta m\), and the larger part is no smaller than it.
Set
\[
 e_m=\sup_{k\ge\lceil\delta m\rceil}
 k^2\frac{w_k^2}{w_{2k}}.
\]
By \eqref{frag:eq:midpoint}, \(e_m\to0\).
Applying \eqref{frag:eq:unbalanced} at the \(q-1\) merging steps gives
\[
 \frac{\prod_{i=1}^q w_{k_i}}{w_m}
 \le
 \left(\frac{e_m}{\delta^2m^2}\right)^{q-1}.
\]
There are at most \((m+1)^{q-1}\) compositions.
As \(L\asymp m\), multiplying this bound by \(L^{q-1}\) proves
\[
 \mathfrak F_{q,\delta}(L,m)
 \le C_{q,\delta,\rho}e_m^{q-1}\longrightarrow0.
\]
\end{proof}

\subsection{An oscillating counterexample}

\begin{theorem}\label{frag:thm:counterexample}
There exists one fixed nonincreasing sequence \(g(j)>0\), with
\(g(1)=1\) and \(g(j)\to0\), which satisfies \eqref{frag:eq:midpoint}.
In particular, all the necessary fragmentation tests in Proposition~\ref{frag:prop:necessary} hold globally for this sequence.
Nevertheless, there are increasing integer sequences \(K_s\) and \(M_s\) such that
\[
 \PP_{K_s,K_s}\{M=K_s\}\longrightarrow1,
 \qquad
 \frac{M}{M_s}\longrightarrow0
 \quad\hbox{under }\PP_{M_s,M_s}.
\]
Thus even the simultaneous validity of all fixed-\(q\) macroscopic fragmentation tests, at all large sizes, does not imply a single macroscopic condensate.
\end{theorem}

\begin{proof}
We construct consecutive blocks
\[
 [K_s,M_s]\cap\NN,
 \qquad
 K_1=2,\qquad
 K_{s+1}=M_s+1,
 \qquad
 M_s\ge2K_s+2.
\]
Set \(g(1)=1\).
On the \(s\)-th block we prescribe
\begin{equation}\label{frag:eq:block-rate}
 g(j)=b_s\left(\frac{j+1}{j}\right)^2,
 \qquad K_s\le j\le M_s.
\end{equation}
The positive number \(b_s\) is chosen before \(M_s\).

Suppose that the rates through \(K_s-1\) have already been fixed.
By making \(b_s\) sufficiently small, we impose the following three conditions.
First,
\[
 b_s\le2^{-s},
 \qquad
 b_s\left(\frac{K_s+1}{K_s}\right)^2\le g(K_s-1).
\]
Second,
\begin{equation}\label{frag:eq:small-A}
 A_s:=w_{K_s-1}b_s^{K_s-1}K_s^2\le2^{-s}.
\end{equation}
Third,
\begin{equation}\label{frag:eq:condensed-start}
 \PP_{K_s,K_s}\{M=K_s\}\ge1-2^{-s}.
\end{equation}
The third condition is possible because all configurations with maximum less than \(K_s\) use only rates already fixed.
Their total unnormalized weight is therefore a fixed finite number.
The total weight of the \(K_s\) completely condensed configurations is
\[
 K_sw_{K_s}
 =
 \frac{K_sw_{K_s-1}}
 {b_s((K_s+1)/K_s)^2},
\]
which tends to infinity as \(b_s\downarrow0\).
The second condition is compatible with this choice because \(K_s-1\ge1\).

Temporarily extend \eqref{frag:eq:block-rate} to every \(j\ge K_s\), without ending the block.
The resulting weights obey the exact identity
\begin{equation}\label{frag:eq:block-weight}
 w_jb_s^j=\frac{A_s}{(j+1)^2},
 \qquad j\ge K_s.
\end{equation}
For this temporary extension, put
\[
 a_j=w_jb_s^j,\qquad
 F_s(t)=\sum_{j=0}^{\infty}a_jt^j,\quad 0\le t\le1.
\]
The finitely many initial coefficients are positive, \(a_0=1\), and
\eqref{frag:eq:block-weight} implies
\[
 F_s(1)<\infty,
 \qquad
 \sum_{j=0}^{\infty}ja_j=\infty.
\]
It follows that
\[
 \mu_s(t)=\frac{tF_s'(t)}{F_s(t)}
\]
increases continuously from zero to infinity as \(t\) increases from zero to one.
Strict increase follows from
\(t\mu_s'(t)=\operatorname{Var}_t(X)>0\).
Thus there is \(t_s\in(0,1)\) for which \(\mu_s(t_s)=1\).

Let \(X_1,X_2,\ldots\) be independent variables with law
\[
 \PP(X=j)=\frac{a_jt_s^j}{F_s(t_s)}.
\]
This law has mean one, positive variance, lattice span one and a finite exponential moment.
Conditioning \(n\) such variables on
\(\sum_{i=1}^nX_i=n\) gives exactly the temporary canonical law
\(\PP_{n,n}\).
The factors \(b_s^{\sum_iX_i}\), \(t_s^{\sum_iX_i}\) and
\(F_s(t_s)^{-n}\) cancel under the conditioning.

For clarity, the elementary local central limit estimate needed here is
\begin{equation}\label{frag:eq:local-lln}
 \PP\left\{\sum_{i=1}^nX_i=n\right\}
 \sim \frac{1}{\sqrt{2\pi n\operatorname{Var}(X)}}.
\end{equation}
It follows directly from Fourier inversion.
Near zero, the characteristic function of \(X-1\) is
\(1-\operatorname{Var}(X)t^2/2+O(|t|^3)\), and is bounded in modulus by
\(\exp(-ct^2)\) on a fixed neighborhood.
On the remaining compact part of \([-\pi,\pi]\), its modulus is strictly less than one because the distribution assigns positive mass to both zero and one.
After the change of variables \(t=y/\sqrt n\), dominated convergence on the near-zero part and the exponentially small remaining integral prove \eqref{frag:eq:local-lln}.

The exponential tail of \(X\), the union bound and \eqref{frag:eq:local-lln} imply that, for every fixed \(\epsilon>0\),
\[
 \PP_{n,n}\{M>\epsilon n\}
 \le C_sn^{3/2}\exp(-c_s\epsilon n)
 \longrightarrow0
\]
under the temporary extension.
We may therefore choose \(M_s\ge2K_s+2\) so large that \(M_s\ge 4K_s\exp(s/A_s)\) and
\begin{equation}\label{frag:eq:fluid-end}
 \PP_{M_s,M_s}
 \left\{M>\frac{M_s}{s+1}\right\}\le2^{-s}.
\end{equation}
Now end the \(s\)-th block at this \(M_s\), and start the next block at
\(K_{s+1}=M_s+1\).
Every occupancy in a configuration of total mass \(M_s\) is at most \(M_s\).
Consequently, all later rate choices leave the canonical law at this endpoint unchanged.
In particular, \eqref{frag:eq:fluid-end} remains valid for the final sequence.

The rate is nonincreasing within each block and across its endpoints.
Since \(b_s\le2^{-s}\) and \(((j+1)/j)^2\le4\), it tends to zero.
Equations \eqref{frag:eq:condensed-start} and \eqref{frag:eq:fluid-end} establish the claimed alternating behavior.

It remains to prove \eqref{frag:eq:midpoint} at every size, including block transitions.
Let \(k\in[K_s,M_s]\).
If \(2k\le M_s\), the exact block formula gives
\[
 k^2\frac{w_k^2}{w_{2k}}
 =
 A_s\frac{k^2(2k+1)^2}{(k+1)^4}
 \le4A_s.
\]
If \(2k>M_s\), Lemma~\ref{frag:lem:balanced} gives
\[
 k^2\frac{w_k^2}{w_{2k}}
 =
 k^2c_{2k}
 \le M_s^2c_{M_s}.
\]
Both \(\lfloor M_s/2\rfloor\) and \(\lceil M_s/2\rceil\) lie in the \(s\)-th block because \(M_s\ge2K_s+2\).
Using \eqref{frag:eq:block-weight} again, we obtain
\[
 M_s^2c_{M_s}
 =
 A_s
 \frac{M_s^2(M_s+1)^2}
 {(\lfloor M_s/2\rfloor+1)^2(\lceil M_s/2\rceil+1)^2}
 \le64A_s.
\]
Thus, in either case,
\[
 k^2\frac{w_k^2}{w_{2k}}\le64A_s.
\]
Since \(A_s\to0\), this proves \eqref{frag:eq:midpoint}.
Lemma~\ref{frag:lem:balanced} now proves every claimed fixed-\(q\) fragmentation test.
On this choice of endpoints, the block formula at \(j,M_s-j,M_s\) also gives
\[
 \chi_{M_s}\ge\frac{A_s}{4}\sum_{j=K_s}^{\lfloor M_s/4\rfloor}\frac1j
 \ge\frac{A_s}{4}\log\frac{M_s}{4K_s}\ge\frac s4 .
\]
\end{proof}
\begin{corollary}\label{cor:second-no-macro}
Under \eqref{frag:eq:midpoint}, \(M^{(2)}/m\to0\) in probability at every fixed positive density.
\end{corollary}
\begin{proof}
On \(M^{(2)}\ge\delta m\), merge the first and second sites in decreasing order of occupancy with ties broken by their indices.
The new maximal site is unique.
For a fixed target and transferred occupancy \(j\), a reverse operation is specified by one empty site.
For \(\delta\le1/2\) there are at most \((L-1)\lfloor m/2\rfloor\) choices of the empty site and \(j\) together.
The weight ratio of each reverse split is at most \(e_m/(\delta^2m^2)\) by \eqref{frag:eq:unbalanced}, with \(e_m\) as in the proof of Lemma~\ref{frag:lem:balanced}.
The probability bound tends to zero since \(L\asymp m\).
For \(\delta>1/2\) the event is empty.
\end{proof}

\subsection{A fixed nonincreasing rate with several macroscopic sites}
\label{sec:multiple-macro}
The preceding example satisfies the second largest site conclusion of Janson even though its largest site fails to contain almost all the mass.
We now use a constant rate on each block to obtain a different example.

\begin{theorem}\label{thm:plateau-rank}
Fix $c>0$.
There are a positive nonincreasing sequence $g_j\to0$ with $g_1=1$ and sequences $m_s\to\infty$, $K_s=o(m_s)$ with the following property.
For each $\rho>0$ and any $L_s$ with $m_s/L_s\to\rho$, the number of sites of size at least $K_s$ under $\PP_{L_s,m_s}$ converges to a positive integer-valued random variable $J$ with
\[
 \PP(J=r)=\frac{(c/\rho)^r/[r!(r-1)!]}
 {\sum_{i\ge1}(c/\rho)^i/[i!(i-1)!]},\qquad r\ge1.
\]
In decreasing order, the occupancies divided by $m_s$ converge in distribution in $\ell^1$ to the ranked coordinates of a uniform point of the $(J-1)$-simplex, with zeros appended.
In particular, $\liminf_{s\to\infty}\PP_{L_s,m_s}(M^{(2)}>m_s/3)>0$.
\end{theorem}

\begin{proof}
Let $K_1=2$ and set $g_1=1$.
Once the rates through $K_s-1$ have been specified, take $0<b_s<2^{-s-1}g_{K_s-1}$ so small that, with
\[
 A_s=w_{K_s-1}b_s^{K_s-1},\qquad m_s=\lfloor\sqrt{c/A_s}\rfloor,
\]
we have $m_s\ge s^2K_s+2$.
Set $g_j=b_s$ on $K_s\le j\le m_s$ and put $K_{s+1}=m_s+1$.
These choices give a single nonincreasing rate sequence tending to zero.
They also give $K_s/m_s\to0$ and $m_s^2 A_s\to c$.

Fix $s$ and write $m=m_s$, $L=L_s$, $K=K_s$, $b=b_s$, and $A=A_s$.
Multiplying the weights by $b^j$ does not change the canonical law.
The modified weights are equal to $A$ for $K\le j\le m$.
For the smaller occupancies let $F(t)=\sum_{j<K}w_j b^jt^j$.
Since $w_j b^j\le 2^{-(s+1)j}$ for $j<K$, we have $F(1),F(2)\to1$.
A variable with probabilities $w_j b^j/F(1)$ on $0\le j<K$ has mean tending to zero.

Let $Z_r$ denote the modified weight of configurations with exactly $r$ occupancies at least $K$.
For $r\ge1$ choose their $r$ sites and let $T$ be the sum of $L-r$ independent variables with the smaller-site law just defined.
Conditional on these smaller occupancies, the total number of possible ordered larger occupancies is the number of weak $r$-compositions of $m-T-rK$.
Thus for $rK\le m$,
\[
 \frac{mZ_r}{F(1)^L}
 =m\binom Lr \left(\frac{A}{F(1)}\right)^r
 \EE\!\left[\mathbf1_{\{T+rK\le m\}}
       \binom{m-T-rK+r-1}{r-1}\right].
\]
The binomial coefficient on the indicated event is at most $m^{r-1}/(r-1)!$.
For fixed $r$, $T/m\to0$ in probability by the mean estimate and $L/m\to1/\rho$.
It follows by bounded convergence that $mZ_r/F(1)^L\to(c/\rho)^r/[r!(r-1)!]$.
For all $r\ge1$ the left hand side is bounded by $C^r/[r!(r-1)!]$ for a constant $C$ independent of $s$.
The term with $r=0$ is at most $m\,2^{-m}(F(2)/F(1))^L$ after normalization and therefore tends to zero.
Summing these estimates proves the stated limit for the number of larger sites.

For fixed $r$ with positive limiting probability, the bounded composition factor divided by $m^{r-1}$ converges to $1/(r-1)!$ in $L^1$ under the smaller-site product law.
Consequently $T/m\to0$ also under the conditional law given $r$.
Given the smaller occupancies, the larger ones, after subtracting $K$ from each, form a uniform weak composition of $m-T-rK$.
The lattice Riemann sums on the simplex give the uniform simplex law after dividing by $m$.
The total mass in the other coordinates is $T/m$, so this convergence also holds for the ranked vectors in $\ell^1$.
The factorial bound permits summation over $r$.
Finally, when $r=2$, the smaller of the two limiting proportions exceeds $1/3$ with probability $1/3$.
\end{proof}

We finally compare the two constructions above with the earlier nonmonotone example of Jeon.
The fixed rate in \cite[(4.3)]{Jeon2010} is a bounded, nonmonotone perturbation of $j^{-\alpha}$ with $\alpha>1$.
For a suitable perturbation, Theorem~4.3 there bounds the largest occupancy by $(1-\delta)n$ with probability tending to one along a subsequence, for some $\delta>0$.
The failure of a sublinear second largest occupancy follows directly from that example.
Indeed its weights satisfy $(j!)^\alpha\le w_j\le B^j(j!)^\alpha$ for some $B\ge1$.
On the event $M\le(1-\delta)n$ and $M^{(2)}\le\eta n$, at least $\delta n$ particles lie outside the largest site, and
$\prod_i \eta_i!\le n^n\eta^{\delta n}$.
There are at most $4^n$ configurations at density one, and the partition function is at least $(n!)^\alpha$.
Hence the event has probability at most $(4Be^\alpha\eta^{\alpha\delta})^n$, which tends to zero for a sufficiently small fixed $\eta>0$.
The distinction in Theorem~\ref{thm:plateau-rank} is the nonincreasing rate and the explicit limiting law.
Theorem~\ref{frag:thm:counterexample} also gives behavior absent in bounded perturbations of a power rate: if $M\le\eta n$, the same weight comparison gives the bound $(4Be^\alpha\eta^\alpha)^n$ at density one.
For a fixed sufficiently small $\eta>0$, this precludes a subsequence with $M/n\to0$ in probability in Jeon's family.

\section{Regular variation does not determine the fluctuation law}
\subsection{Setting and result}
Let $g_j>0$ be nonincreasing, $g_1=1$, and put $w_0=1$, $w_j=\prod_{i=1}^j g_i^{-1}$.
For $L$ sites and $m$ particles, the canonical law is
\[
 \PP_{L,m}(\eta)=Z_{L,m}^{-1}\prod_{i=1}^Lw_{\eta_i},
 \qquad \sum_{i=1}^L\eta_i=m.
\]
Let $M$ and $M_2$ be the largest and second largest occupancies, with ties counted, and put $R=m-M$.
Assume $m/L\to\rho\in(0,\infty)$ and
\begin{equation}\label{rv:rv}
 \frac{g_{\lfloor tm\rfloor}}{g_m}\longrightarrow t^{-\alpha}
 \quad(t>0),\qquad \alpha>0.
\end{equation}
In particular $g_m\to0$.
No interpolation or differentiability of the discrete rate is assumed.

\begin{theorem}\label{rv:th:rv}
Fix $\beta\in(0,1)$ and let $h=\lceil m^\beta\rceil$.
For every $\delta>0$ and $K>0$,
\[
 m^K\PP_{L,m}\{R>\delta m\ \hbox{or}\ M_2\ge h\}\longrightarrow0.
\]
If $Lg_m\to\infty$, then
\[
 \frac{R}{Lg_m}\longrightarrow1\quad\hbox{in probability}.
\]
\end{theorem}

The next example has the first-order behavior in Theorem~\ref{rv:th:rv}.
The two bands are close on the scale of the residual mass but far apart on the scale of its square root.

\begin{theorem}\label{rv:th:counter}
There exists one fixed nonincreasing positive sequence $g_j\sim j^{-3/4}$, with $g_1=1$, and integers $m_s\to\infty$ such that the following hold at $L=m=m_s$.
There are three deterministic integers $k_s^-<b_s<k_s^+$, with $k_s^{\pm}\sim m_sg_{m_s}$ and
\[
 \frac{k_s^+-k_s^-}{\sqrt{m_sg_{m_s}}}\longrightarrow\infty,
\]
for which, writing $p_s(k)=\PP_{m_s,m_s}(R=k)$,
\[
 \sqrt{m_sg_{m_s}}\,p_s(k_s^\pm)\longrightarrow\frac1{2\sqrt{2\pi}},
 \qquad \sqrt{m_sg_{m_s}}\,p_s(b_s)\longrightarrow0.
\]
For all sufficiently large $s$, the probability at $b_s$ is strictly smaller than at either outer integer.
Thus the law is not unimodal along this subsequence.
Moreover for every choice of deterministic real centres $a_s$, the laws of $(R-a_s)/\sqrt{m_sg_{m_s}}$ are not tight along this subsequence.
No ordinary moving Poisson approximation is possible: in fact,
\[
 \lim_{s\to\infty}\inf_{\vartheta\ge0}d_{\TV}\bigl(\mathcal L(R),\operatorname{Poisson}(\vartheta)\bigr)=\tfrac12.
\]
Nevertheless Theorem~\ref{rv:th:rv} applies to this fixed rate.
\end{theorem}

\subsection{Discrete estimates}
Write $N=L-1$, $u=g_m$, and
\[
 F_h(z)=\sum_{j=0}^{h-1}w_jz^j,
 \qquad \pi_{h,z}(j)=\frac{w_jz^j}{F_h(z)}\mathbf1_{\{0\le j<h\}}.
\]
The following uniform estimates are useful.

\begin{lemma}\label{rv:lem:summability}
For every fixed integer $r\ge0$ and $\ell\ge1$, uniformly for $0<z\le g_h$,
\[
 \sum_{j=\ell}^{h-1} j^r w_j z^j\le C_{r,\ell} z^\ell.
\]
In particular, as $z\to0$,
\[
 F_h(z)=1+z+O(z^2),\qquad
 \EE_{\pi_{h,z}}X=z+O(z^2),\qquad
 \Var_{\pi_{h,z}}X=z+O(z^2).
\]
\end{lemma}
\begin{proof}
From \eqref{rv:rv} at $t=1/2$, for all large $j$ one has $g_j/g_{\lfloor j/2\rfloor}\le c_0<1$.
Monotonicity gives
\[
 w_jg_j^j=\prod_{i=1}^j\frac{g_j}{g_i}\le c_0^{\lfloor j/2\rfloor}.
\]
Also $g_j^{-1}\le Cj^C$, by iterating the bounded ratio $g_{\lfloor j/2\rfloor}/g_j$ down the dyadic scales.
Since $z\le g_h\le g_j$ for $j<h$, it follows that
\[
 \sum_{j=\ell}^{h-1}j^r w_jz^j
 \le z^\ell\sum_{j=\ell}^{\infty}j^r w_jg_j^{j-\ell}\le C_{r,\ell}z^\ell.
\]
The last three assertions follow by isolating $j=0,1$ and using $w_1=1$.
\end{proof}

\begin{proof}[Proof of Theorem~\ref{rv:th:rv}]
First, if two sites have occupancies at least $h$, merge them into one site and empty the other.
For integers $a,b\ge h$, monotonicity of $g_j$ gives
\[
 \frac{w_aw_b}{w_{a+b}}\le\frac{w_h^2}{w_{2h}}.
\]
Indeed the ratio is nonincreasing in either argument.
There are at most $L^2(m+1)$ reverse choices, so
\[
 \PP_{L,m}(M_2\ge h)\le L^2(m+1)\frac{w_h^2}{w_{2h}}.
\]
Moreover,
\[
 \log\frac{w_{2h}}{w_h^2}
 =\sum_{i=1}^h\log\frac{g_i}{g_{h+i}}
 \ge\sum_{\lceil h/2\rceil\le i\le h}\log\frac{g_h}{g_{h+\lceil h/2\rceil}}
 \ge c h
\]
for all large $h$, by \eqref{rv:rv} at $t=3/2$ and monotonicity (the integer rounding can equivalently be handled by squeezing between two fixed multipliers).
This proves a superpolynomial bound on the second maximum.

Let $S$ be a sum of $N$ independent variables with law $\pi_{h,u}$.
The canonical partition function satisfies
\begin{equation}\label{rv:denom}
 Z_{L,m}\ge Lw_mF_h(u)^N\Pr_u(S\le m/4).
\end{equation}
To see this, put a unique giant of mass $m-S$ at any one of the $L$ sites and retain all other occupancies below $h$.
Its weight satisfies $w_{m-S}/w_m=\prod_{i=m-S+1}^m g_i\ge u^S$.
Lemma~\ref{rv:lem:summability} gives $\EE_uS=O(Lu)=o(m)$, so the probability in \eqref{rv:denom} tends to one.

Define $D_m=\sum_{i=1}^m\log(g_i/g_m)$.
Iterating the uniformly bounded dyadic ratio, and using monotonicity between consecutive dyadic levels, gives $g_i/g_m\le C(m/i)^C$ for all $1\le i\le m$.
Consequently $D_m\le Cm+C\sum_{i=1}^m\log(m/i)=O(m)$.
Also
\[
 A_m=\log(g_h/g_m)\ge c\log m
\]
for large $m$, by iteration of the dyadic ratio bounded below by a constant greater than one; since $h=m^{\beta}(1+o(1))$, the number of dyadic steps between $h$ and $m$ is bounded below by a positive multiple of $\log m$.
Put $\theta=A_m/2$ and $z=u e^\theta=\sqrt{g_mg_h}$.
Thus $z\le g_h$ and $z\to0$.
For $0\le k\le m$,
\[
 \frac{w_{m-k}}{w_m}\le u^k e^{D_m}.
\]
After deleting a site attaining the maximum, the contribution to $Z_{L,m}$ of configurations with $R>\delta m$ and $M_2<h$ is therefore at most
\[
 Lw_m e^{D_m}F_h(u)^N\Pr_u(S>\delta m).
\]
The exponential bound for the independent sum is
\[
 \Pr_u(S>\delta m)\le
 \exp\{-\theta\delta m+N[\log F_h(z)-\log F_h(u)]\}.
\]
By Lemma~\ref{rv:lem:summability}, $\log F_h(z)=O(z)$.
Dividing by \eqref{rv:denom}, the resulting probability is bounded by $e^{-c_\delta m\log m}$ for large $m$.
This proves the first assertion.

For the second assertion, fix $0<\delta<1/2$ and condition on $R\le d=\lfloor\delta m\rfloor$, $M_2<h$.
The giant is unique on this event.
Let $b_k=[x^k]F_h(x)^N$.
The conditional residual mass has weights $b_k w_{m-k}/w_m$ on $0\le k\le d$.
Put $v=g_{m-d}$.
The ratio of these weights to $b_k u^k$ is nondecreasing in $k$, since its successive ratio is $g_{m-k}/u\ge1$.
The ratio to $b_k v^k$ is nonincreasing, since $g_{m-k}/v\le1$ for $k<d$.
It follows that the conditional residual law is stochastically bounded below and above by the laws of the product sums at $u$ and $v$, each conditioned on being at most $d$.
For clarity, monotone likelihood ratios imply these stochastic bounds by taking the covariance of a monotone likelihood ratio with the increasing indicators $\mathbf1_{\{k\ge\ell\}}$ under the reference law.
The truncation of the product sums changes their probabilities by $o(1)$ because their means are $o(m)$.
For large $m$ both $u,v\le g_h$, and $v/u\to(1-\delta)^{-\alpha}$ by \eqref{rv:rv} and monotonicity.
If $Lu\to\infty$, Lemma~\ref{rv:lem:summability} and Chebyshev's inequality show that the two product sums, divided by $Lu$, concentrate respectively at $1$ and $(1-\delta)^{-\alpha}$.
Given any fixed tolerance, choose $\delta$ sufficiently small and then use the stochastic bounds and the first assertion to remove the conditioning.
This proves $R/(Lu)\to1$ in probability.
\end{proof}

\subsection{A fixed rate with two separated bands of residual mass}
\begin{proof}[Proof of Theorem~\ref{rv:th:counter}]
Fix $\alpha=3/4$ and choose integers $m_s$ growing sufficiently rapidly that the finite modification intervals described below are disjoint.
At one such $m=m_s$, set $N=m-1$,
\[
 v=m^{-\alpha},\qquad \eta=m^{-(1-\alpha)/4},\qquad u=v e^{-\eta},\qquad \lambda=Nv.
\]
Define the integer $b$ by rounding
\begin{equation}\label{rv:balanced}
 b=\frac{N[\log(1+v)-\log(1+u)]}{\eta}+O(1).
\end{equation}
Modify the rate $g_j=j^{-\alpha}$ by setting
\[
 g_j=\begin{cases}
 v,&m-\lceil3Nv\rceil\le j\le m-b,\\
 u,&m-b+1\le j\le\lfloor m e^{\eta/\alpha}\rfloor,
 \end{cases}
\]
and keep the original rate elsewhere.
At the left boundary the original rate is at least $v$; at the right boundary the resumed original rate is at most $u$.
The two levels within the interval satisfy $v>u$.
Thus the resulting fixed sequence is nonincreasing, and $g_1=1$ by choosing $m_1$ large.
It satisfies $g_j/j^{-\alpha}\to1$: within the first interval $j/m=1+O(v)$, and within the second $j/m\in[1-O(v), e^{\eta/\alpha}]$.
In particular it satisfies \eqref{rv:rv}, and at this system size $g_m=u$.

Let $h=\lceil m^{1/2}\rceil$ and $H=\lfloor2Nv\rfloor$.
Since $Nu\sim Nv\to\infty$, Theorem~\ref{rv:th:rv} gives
\begin{equation}\label{rv:good}
 \PP_{m,m}(R\le H,\ M_2<h)\longrightarrow1.
\end{equation}
On $0\le k\le H$, the exact factor from the giant is
\begin{equation}\label{rv:exactpiece}
 \frac{w_{m-k}}{w_m}=
 \begin{cases}u^k,&k\le b,\\ e^{-b\eta}v^k,&k>b.\end{cases}
\end{equation}
Indeed the last $b$ rate factors are $u$ and the earlier rate factors needed in this interval are $v$.
On the event in \eqref{rv:good} the giant is unique.
Summing over the $m$ possible giant sites and over the ordered background gives conditional weights $[x^k]F_h(x)^N$ times \eqref{rv:exactpiece}.

For $z=u,v$, let $S_z$ be the sum of $N$ independent variables of law $\pi_{h,z}$, and let $B_z$ have binomial law with parameters $N,z/(1+z)$.
Lemma~\ref{rv:lem:summability} implies
\begin{equation}\label{rv:binomapprox}
 \|\mathcal L(S_z)-\mathcal L(B_z)\|_{\TV}\le C Nz^2,
 \qquad F_h(z)^N=(1+z)^N(1+o(1)).
\end{equation}
The first estimate follows by conditioning every independent variable to be at most one; the total cost is at most $CNz^2$.
The second follows from $F_h(z)=1+z+O(z^2)$ and $Nv^2\to0$.
Define the two binomial means $\mu_z=Nz/(1+z)$.
Since $\eta\to0$ and $\lambda=Nv$,
\begin{equation}\label{rv:centresgap}
 b-\mu_u\sim \mu_v-b\sim\tfrac12\lambda\eta,
 \qquad \lambda\eta/\sqrt\lambda\longrightarrow\infty.
\end{equation}
Indeed the expression in \eqref{rv:balanced} before rounding is the average of $N e^t/(1+e^t)$ over $t\in[\log v-\eta,\log v]$.
Its derivative $N e^t/(1+e^t)^2$ is uniformly $(1+o(1))\lambda$ there, so the two distances from the endpoints are $(1+o(1))\lambda\eta/2$.
The rounding error is negligible.
It follows by Chebyshev's inequality and \eqref{rv:binomapprox} that
\[
 \Pr(S_u\le b)\to1,\qquad \Pr(b<S_v\le H)\to1.
\]
The two unnormalized branch masses are accordingly
\[
 F_h(u)^N(1+o(1)),\qquad e^{-b\eta}F_h(v)^N(1+o(1)).
\]
Their ratio tends to one by \eqref{rv:balanced} and \eqref{rv:binomapprox}, since the rounding changes the exponent by $O(\eta)$.
Combining \eqref{rv:good} with these exact conditional weights proves
\begin{equation}\label{rv:mixture}
 \left\|\mathcal L_{\PP_{m,m}}(R)-\tfrac12\mathcal L(B_u)-\tfrac12\mathcal L(B_v)\right\|_{\TV}\longrightarrow0.
\end{equation}
For any centre and any fixed $T$, choose the component whose mean is farther from that centre.
Its mean is at least half the separation in \eqref{rv:centresgap} away.
Since $\Var(B_z)\sim\lambda$, Chebyshev's inequality shows that the probability this component assigns to the interval of radius $T\sqrt{mu}$ tends to zero, uniformly in the centre.
By \eqref{rv:mixture} the resulting lower limit for the canonical probability outside the interval is at least $1/2$.
Thus no choice of centres makes the stated sequence tight.
The same mixture gives the asserted lower bound for every Poisson approximation.
Indeed, since $R/\lambda\to1$, for $\vartheta<\lambda/2$ or $\vartheta>2\lambda$, Chebyshev's inequality for the Poisson law gives a total variation lower bound tending to one, uniformly in these parameter ranges, by using the event $3\lambda/4\le R\le5\lambda/4$.
For $\lambda/2\le\vartheta\le2\lambda$, the Poisson law assigns probability at least $1-T^{-2}$ to the interval of radius $T\sqrt{\vartheta}$ about its mean.
For each fixed $T$, the equally weighted mixture in \eqref{rv:mixture} therefore assigns at most $1/2+o(1)$ to any such interval, uniformly in the centre.
The total variation distance is therefore at least \(1/2-T^{-2}-o(1)\), and then \(T\to\infty\) proves the lower bound.
In fact that bound is sharp: choosing the Poisson mean \(\mu_u\), the sparse-binomial comparison in Lemma~\ref{lem:sparse-binomial-poisson} and the mixture formula give an upper bound \(1/2+o(1)\).
Since each component has variance \(O(\lambda)\) and the means are separated by much more than \(\sqrt\lambda\), under the two-peak subsequence one also has
\[
 \frac{R-(\mu_u+\mu_v)/2}{(\mu_v-\mu_u)/2}
 \ \Rightarrow\ \tfrac12\delta_{-1}+\tfrac12\delta_1 .
\]
Indeed, Chebyshev's inequality gives concentration at the respective scaled means, and \eqref{rv:mixture} transfers the resulting weak convergence.

It remains to verify strict inequalities for the actual lattice probabilities, rather than infer them solely from total variation convergence.
Let $k^-,k^+$ be the integers nearest $\mu_u,\mu_v$, respectively.
For each sufficiently large $m$, $k^-<b<k^+$ and all three integers are at most $H$.
The binomial local Gaussian estimate gives
\[
 \begin{aligned}
 \sqrt\lambda\Pr(B_u=k^-)&\to(2\pi)^{-1/2},\qquad
 \sqrt\lambda\Pr(B_v=k^+)\to(2\pi)^{-1/2},\\
 \sqrt\lambda\Pr(B_u=b)&\to0.
 \end{aligned}
\]
For completeness the uniform local estimate follows by Fourier inversion: for a binomial parameter $p\to0$ with $Np\to\infty$, after scaling by $\sqrt{Np}$ the centred characteristic functions converge to $e^{-t^2/2}$, and the bound $|1-p+pe^{it}|^N\le e^{-Np(1-p)(1-\cos t)}$ gives an integrable Gaussian majorant on the scaled Fourier interval.
Here $\mu_z\sim\lambda$ and \eqref{rv:centresgap} places $b$ at a diverging Gaussian distance from $\mu_u$.
The error in each point probability in \eqref{rv:binomapprox}, multiplied by $\sqrt\lambda$, tends to zero because $\sqrt{Nv}\,Nv^2\to0$ for $\alpha=3/4$.
Using \eqref{rv:exactpiece} and the branch normalizations therefore supplies the desired local estimates on the event in \eqref{rv:good}.
At any of the three chosen values of $k$ the only configurations excluded from that event have $M_2\ge h$, whose total probability is superpolynomially small by Theorem~\ref{rv:th:rv}.
Since $m g_m=mu\sim\lambda$, the local limits hold for the unconditional canonical probabilities, proving the theorem.
\end{proof}

\section{Discrete sufficient conditions for residual fluctuations}
\subsection{The discrete condition and the conclusion}
Regular variation alone does not control the local changes in the rate that caused the two bands in Theorem~\ref{rv:th:counter}.
We now bound increments of $-\log g_j$ near the total mass and impose a separate condition on the cost of splitting a large occupancy.
As before, the rates are positive and nonincreasing, $g_1=1$, and $g_j\to0$.
Put
\[
 \begin{gathered}
 A_j=-\log g_j,\qquad w_0=1,\qquad w_j=\prod_{i=1}^j g_i^{-1},\\
 D_j=jA_j-\sum_{i=1}^jA_i,\qquad B_h=\sum_{i=1}^h(A_{h+i}-A_i).
 \end{gathered}
\]
Let $\widehat A$ be the continuous function that is affine on each interval $[j,j+1]$ and equals $A_j$ at its integer endpoints.
Write $\widehat g=\exp(-\widehat A)$.
This interpolation is used only to specify one centre, not as a regularity assumption on the rates.

Assume
\begin{equation}
 A_j\le C_0\log(j+1),\qquad
 \frac{D_j}{\log(j+1)}\longrightarrow\infty,\qquad
 jg_j\longrightarrow\infty.                                      \label{disc:weight}
\end{equation}
For every sufficiently large integer $m$, choose an integer $h_m\to\infty$ such that $h_m=o(m)$.
Set
\[
 \ell_m=A_m-A_{h_m},\qquad
 \tau_m=\min\{1,\ell_m/4\},\qquad
 Q_m=\max_{\substack{j\ge1\\{}[j,j+1]\cap[m/2,m+1]\ne\varnothing}}
                  (A_{j+1}-A_j).
\]
We require
\begin{equation}
 \frac{B_{h_m}}{\log m}\to\infty,\qquad
 \ell_m>0,\qquad
 \frac{D_m}{m\ell_m}\to0,\qquad
 \tau_m\sqrt{mg_m}\to\infty,\qquad
 \sup_m\frac{mQ_m}{\tau_m}<\infty .                              \label{disc:cut}
\end{equation}
Only eventual bounds are intended.
In particular $\ell_m$ is allowed to tend to zero.

For $L$ sites and $m$ particles, define
\[
 Z_{L,m}=\sum_{\substack{\eta\in\mathbb N_0^L\\\sum_i\eta_i=m}}
              \prod_{i=1}^Lw_{\eta_i},
 \qquad
 \Pp_{L,m}(\eta)=Z_{L,m}^{-1}\prod_{i=1}^Lw_{\eta_i}.
\]
Let $M$ and $M^{(2)}$ be the largest and second largest occupancies, counting ties, and let $R=m-M$.
Delete the first coordinate attaining the maximum and retain the order of the other coordinates to obtain $\xi$.
For an integer $h\ge2$, put
\[
 F_h(z)=\sum_{j=0}^{h-1}w_jz^j,\quad
 \pi_{h,z}(j)=\frac{w_jz^j}{F_h(z)}1_{\{0\le j<h\}},\quad
 \mu_h(z)=\frac{zF_h'(z)}{F_h(z)},\quad
 \sigma_h^2(z)=z\mu_h'(z).
\]
The parameter $a_L$ in the following theorem is the mean of the approximating product sum.
It need not equal the mean under the canonical law.

\begin{theorem}\label{disc:main}
Suppose \eqref{disc:weight}--\eqref{disc:cut} hold.
Let $m=m_L$ be integers with $m/L\to\rho\in(0,\infty)$, and put $N=L-1$.
For all sufficiently large $L$, the equation
\begin{equation}
 a_L=N\mu_{h_m}(\widehat g(m-a_L))                              \label{disc:fp}
\end{equation}
has a unique solution in $[Lg_m/2,2Lg_m]$.
Writing $z_L=\widehat g(m-a_L)$ and $V_L=N\sigma_{h_m}^2(z_L)$, one has
\[
 z_L=g_m+O(g_m^2),\qquad
 a_L\sim V_L\sim Lg_m,\qquad
 a_L=Lg_m+O(Lg_m^2+g_m).
\]
The entire residual vector and residual mass satisfy
\begin{equation}
 d_{\TV}\bigl(\mathcal L(\xi),\pi_{h_m,z_L}^{\otimes N}\bigr)\to0,
 \qquad
 d_{\TV}\bigl(\mathcal L(R),\Pois(a_L)\bigr)\to0.                 \label{disc:TV}
\end{equation}
Moreover,
\[
 \frac{R}{Lg_m}\to1\ \hbox{in probability},\qquad
 \frac{R-a_L}{\sqrt{V_L}}\Rightarrow\mathcal N(0,1).
\]
For every fixed $b>0$ and $Z\sim\mathcal N(0,1)$,
\begin{equation}
 \E\left|\frac{R-a_L}{\sqrt{V_L}}\right|^b\to\E|Z|^b,             \label{disc:mom}
\end{equation}
and all fixed signed integer moments converge as well.
With $\varphi(x)=(2\pi)^{-1/2}e^{-x^2/2}$, one also has
\begin{equation}
 \sup_{k\in\mathbb Z}
 \left|\sqrt{V_L}\Pp_{L,m}(R=k)
       -\varphi\left(\frac{k-a_L}{\sqrt{V_L}}\right)\right|\to0.  \label{disc:llt}
\end{equation}
Thus $\E R=a_L+o(\sqrt{V_L})$ and $\Var R\sim V_L$.
The same central and local limits hold using the actual mean and standard deviation.
\end{theorem}

\subsection{Weight entropy and global localization}
\begin{lemma}\label{disc:sum}
For every fixed integer $b\ge1$ and every fixed real $c\ge0$, there is a finite constant $C_{b,c}$ such that
\[
 \sum_{j=b}^{h-1}j^c w_jz^j\le C_{b,c}z^b
 \quad (h\ge2,\ 0<z\le g_h).
\]
Consequently $F_h(z)=1+z+O(z^2)$, $\mu_h(z)=z+O(z^2)$, and
$\sigma_h^2(z)=z+O(z^2)$ uniformly in this range as $z\to0$.
Every fixed positive moment of $\pi_{h,z}$ is $O(z)$.
\end{lemma}
\begin{proof}
The exact identity $w_jg_j^j=e^{-D_j}$ and \eqref{disc:weight} imply
\[
 \sum_{j=b}^{\infty} j^c g_j^{-b}e^{-D_j}<\infty.
\]
Indeed $g_j^{-b}\le(j+1)^{C_0b}$, whereas $D_j/\log(j+1)\to\infty$.
For $b\le j<h$, monotonicity gives $z\le g_h\le g_j$ and hence
$w_jz^j\le z^b g_j^{-b}e^{-D_j}$.
The stated expansions follow by separating $j=0,1$ and applying the bound with $b=2$.
\end{proof}

The following quantitative merge bound is purely discrete.
For $a,b\ge0$, the ratio $w_{a+b}/(w_aw_b)$ is nondecreasing in either variable.
Choose two occupancies at least $h$ by a fixed deterministic rule and replace them by their sum and zero.
The weight grows by at least $w_{2h}/w_h^2=e^{B_h}$.
A target configuration has at most $L^2(m+1)$ preimages, specified by two positions and the first original occupancy.
Thus
\begin{equation}
 \Pp_{L,m}(M^{(2)}\ge h)\le L^2(m+1)e^{-B_h}.                    \label{disc:merge}
\end{equation}
For $h=h_m$, this is smaller than every fixed negative power of $L$.

Put $u=g_m$, $h=h_m$, and let $S$ be the sum of $N$ independent variables with law $\pi_{h,u}$.
Its mean is $O(Lu)=o(m)$.
Every background vector with $S\le m/4$ has exactly $L$ preimages formed by inserting its unique largest coordinate $m-S$.
Since $h=o(m)$, all these configurations are eligible eventually.
Also
\[
 \frac{w_{m-S}}{w_m}=\prod_{j=m-S+1}^{m}g_j\ge u^S.
\]
Consequently
\begin{equation}
 Z_{L,m}\ge Lw_mF_h(u)^N\Pp(S\le m/4).                           \label{disc:lower}
\end{equation}
For every $0\le s\le m$,
\[
 \frac{w_{m-s}}{w_m}
 =u^s\exp\left(\sum_{j=m-s+1}^{m}(A_m-A_j)\right)\le u^s e^{D_m}.
\]
Mark one maximal coordinate and then drop the condition that it dominate the background.
Together with \eqref{disc:lower}, this gives, for fixed $\delta>0$,
\[
 \Pp_{L,m}(R\ge\delta m,\ M^{(2)}<h)
 \le\frac{e^{D_m}\Pp(S\ge\delta m)}{\Pp(S\le m/4)}.
\]
The factor $F_h(u)^N$ has cancelled before the tail estimate.

Take $\theta=\ell_m/2$.
Then $ue^\theta=\sqrt{g_mg_h}\to0$ and $ue^\theta\le g_h$.
Lemma \ref{disc:sum} implies
\[
 \log F_h(ue^\theta)-\log F_h(u)
 =\int_0^\theta \mu_h(ue^t)\,dt
 \le C\theta\sqrt{g_mg_h}=o(\theta).
\]
Chernoff's bound and $L/m\to1/\rho$ therefore give
\[
 e^{D_m}\Pp(S\ge\delta m)
 \le \exp\bigl(D_m+o(m\theta)-\delta m\theta\bigr)
 \le \exp(-c_\delta m\ell_m)
\]
eventually.
The assumptions imply $m\ell_m/\log m\to\infty$, because
$D_m/\log m\to\infty$ and $D_m/(m\ell_m)\to0$.
Together with \eqref{disc:merge}, this proves
\begin{equation}
 L^K\Pp_{L,m}(R>\delta m\ \hbox{or}\ M^{(2)}\ge h_m)\to0
 \quad\hbox{for every fixed }\delta,K>0.                         \label{disc:bad}
\end{equation}

\subsection{The corrected centre and the shrinking tilt window}
In this section suppress the subscripts $L,m$ when no confusion is possible.
For $a\in[Lu/2,2Lu]$, all arguments lie in $[m/2,m+1]$ eventually.
The interpolated function is Lipschitz there, with Lipschitz constant $Q_m$.
Hence
\[
 0\le\log\frac{\widehat g(m-a)}{u}\le Q_ma=O(u\tau_m)=O(u).
\]
The same bound divided by $\ell_m$ is $O(u)$.
Thus $z=\widehat g(m-a)=u+O(u^2)$ lies below $g_h$, with room for an exponential tilt of size $\tau_m$.
Lemma \ref{disc:sum} gives
\[
 N\mu_h(\widehat g(m-a))=Lu+O(Lu^2+u).
\]
At points of differentiability its derivative in $a$ is
\[
 N\sigma_h^2(\widehat g(m-a))\,\widehat A'(m-a)
 \le C Lu Q_m=O(u).
\]
The map is absolutely continuous, so this is also a global Lipschitz bound on the interval.
It maps the interval into itself and is a contraction eventually.
This proves \eqref{disc:fp} and the centre estimates, including $V\sim a$.

Let \(X_1,\ldots,X_N\) be independent with law \(\pi_{h,z}\) at this value of \(z\), and put \(S=\sum_{i=1}^N X_i\).
Uniformly for $|t|\le\tau=\tau_m$, the tilted fugacity $ze^t$ remains below $g_h$.
The second derivative of the log moment generating function is $N\sigma_h^2(ze^t)\le Ca$.
It follows that
\begin{equation}
 \Pp(|S-a|\ge d)\le2e^{-c\psi(d)},\qquad
 \psi(d)=\min\{d^2/a,\tau d\}.                                   \label{disc:tail}
\end{equation}
The constants are independent of $m,L,d$.
By assumption $\tau\sqrt a\to\infty$.
The uniform third absolute central moment of one coordinate is $O(z)$, so Lyapunov's theorem gives $(S-a)/\sqrt V\Rightarrow\mathcal N(0,1)$.

Choose a fixed small $\delta>0$ later, and condition the canonical law on
\[
 \mathcal A=\{R\le\lfloor\delta m\rfloor,\ M^{(2)}<h\}.
\]
Choose an integer $k_0$ with $|k_0-a|\le1/2$.
Define
\[
 W(k)=w_{m-k}z^{-k}\quad(0\le k\le\lfloor\delta m\rfloor),\qquad
 H(k)=
 \begin{cases}
 W(k)/W(k_0),&0\le k\le\lfloor\delta m\rfloor,\\
 0,&\text{otherwise}.
 \end{cases}
\]
Every vector in this conditional event has exactly $L$ preimages.
Therefore the exact likelihood ratio of its residual vector with respect to the product law is
\begin{equation}
 \frac{H(\sum_i x_i)}{\E H(S)}.                                  \label{disc:RN}
\end{equation}
For $k$ and $k+1$ in the cutoff, the discrete ratio
$W(k+1)/W(k)=g_{m-k}/z$ and the Lipschitz bound for $\widehat A$ give
\begin{equation}
 |\log H(k)|\le 2Q_m(|k-a|^2+1).                                 \label{disc:logH}
\end{equation}
No differentiation of the discrete rate sequence has been used.

Let $B=\sup mQ_m/\tau_m<\infty$.
Eventually $a\le\delta m$, and for $d=|k-a|$ on this support,
\[
 d^2\le\frac{\delta m}{\tau}\psi(d).
\]
Consequently $H(k)\le e^{2Q_m}\exp(2\delta B\psi(d))$.
Choose $\delta$ so small that $2\delta B<c/32$, with $c$ from \eqref{disc:tail}.
The random variable $Y=\psi(|S-a|)$ satisfies $\Pp(Y>y)\le2e^{-cy}$.
For \(\gamma=2\delta B<c\), integration of that tail gives
\[
 \EE[e^{\gamma Y}\mathbf1_{\{Y\ge v\}}]\le \frac{2c}{c-\gamma}e^{-(c-\gamma)v}\qquad(v\ge0).
\]
This gives uniform integrability of the likelihood bound.
For each fixed $T$, the central window $|S-a|\le T\sqrt a$ has
$|\log H(S)|\le C Q_m(T^2a+1)\to0$.
Also $\psi(T\sqrt a)=T^2$ eventually.
Taking $m\to\infty$ first and then $T\to\infty$ yields
\[
 \E|H(S)-1|\to0,\qquad \E H(S)\to1.
\]
The identity \eqref{disc:RN} and \eqref{disc:bad} prove the vector conclusion in \eqref{disc:TV}.
The law of large numbers and the centred central limit theorem follow at once.

\subsection{Unbounded observables and the moving Poisson law}
We record why the stronger conclusions also transfer; they do not follow from total variation alone.
The likelihood-weighted form of \eqref{disc:tail} gives
\[
 \Pp_{L,m}(|R-a|\ge d\mid\mathcal A)\le C e^{-c'\psi(d)}.
\]
For $d=t\sqrt a$, this exponent is
$\min\{t^2,\tau\sqrt a\,t\}$.
Since $\tau\sqrt a\to\infty$, integration gives uniform bounds for every fixed normalized moment, and hence convergence of those moments.
The complement of $\mathcal A$ is superpolynomially small by \eqref{disc:bad}; its contribution is at most a fixed power of $m$ times that probability.
This proves \eqref{disc:mom} and the signed moment assertions.

To prove the local limit, let \(X\sim\pi_{h,z}\) and \(f(t)=\EE e^{it(X-\EE X)}\).
Writing \(\pi(j)=\pi_{h,z}(j)\), we have
\[
 |f(t)|^2=1-2\sum_{j<k}\pi(j)\pi(k)(1-\cos((k-j)t))
 \le1-cz(1-\cos t)
 \qquad (|t|\le\pi).
\]
Here we used \(\pi(0)\ge c\) and \(\pi(1)\ge cz\).
For fixed \(v\), the third absolute central moment bound \(O(z)\) and \(Nz\asymp V\) show that
\[
 N\log f(v/\sqrt V)=-v^2/2+O_v(V^{-1/2}+N^{-1}).
\]
On the full Fourier interval \(|v|\le\pi\sqrt V\), the bound on \(|f|\) gives \(|f(v/\sqrt V)|^N\le e^{-c'v^2}\).
Extending the integrand by zero off this interval gives \(L^1(dv)\) convergence to \(e^{-v^2/2}\).
Fourier inversion now gives the uniform local limit for \(S\), because the inverse-transform phase has modulus one for every integer \(k\).

Split the summands into two groups of comparable size.
The same Fourier bound gives a maximum point probability at most \(C/\sqrt a\) for each partial sum.
If \(S=k\), one of the partial sums differs from its mean by at least \(|k-a|/2\).
Apply the Chernoff bound used in \eqref{disc:tail} to that sum, and the point-probability bound to the other.
Since \(\psi(d/2)\ge\psi(d)/4\), this gives
\[
 \PP(S=k)\le Ca^{-1/2}e^{-c_1\psi(|k-a|)} .
\]
Choose \(\delta\) small enough that \(2\delta B<c_1/2\).
The pointwise likelihood estimate then transfers this bound to the canonical conditional law, with a smaller constant in the exponent.
On \(|k-a|\le T\sqrt a\) the likelihood converges to one uniformly for every fixed \(T\).
Off this window the transferred bound is at most \(Ca^{-1/2}e^{-c_2 T^2}\) for fixed \(T\) and all sufficiently large \(m\).
Taking \(m\to\infty\) before \(T\to\infty\), and using \(\sqrt V\,\PP_{L,m}(\mathcal A^c)\to0\), proves \eqref{disc:llt}.
Finally the first two moment limits give \((\EE R-a)/\sqrt V\to0\) and \(\Var R/V\to1\).
The corresponding change in the Gaussian profile tends to zero uniformly, by continuity on compact intervals and Gaussian decay in the tails.

Here is a short argument for the ordinary Poisson approximation.
Set $\lambda_j=N\pi_{h,z}(j)$, $1\le j<h$, and take independent $Y_j\sim\Pois(\lambda_j)$.
The histogram of the product law and $(Y_j)$ have the same multinomial conditional distribution given their total numbers of positive coordinates.
Those totals are respectively $\operatorname{Bin}(N,p)$ and $\Pois(Np)$, where $p=1-\pi(0)\to0$.
The bound of Barbour and Hall \cite{BH1984},
\[
 d_{\TV}(\operatorname{Bin}(N,p),\Pois(Np))\le(1-e^{-Np})p,
\]
gives approximation of the entire histogram in total variation.
The qualitative bound also follows from Lemma~\ref{lem:sparse-binomial-poisson}.
Thus $R$ is close in total variation to $T=\sum_{j=1}^{h-1}jY_j$.

Write $T=Y_1+W_*$ and let $B_*$ be an independent Poisson variable of mean $\E W_*$.
Then $Y_1+B_*\sim\Pois(a)$, exactly.
Lemma \ref{disc:sum} gives
\[
 \Var W_*+\E W_*=\sum_{j=2}^{h-1}(j^2+j)\lambda_j\le CNz^2,
 \qquad \E|W_*-B_*|\le C\sqrt{Nz^2}.
\]
For $Y\sim\Pois(\lambda)$, its unimodal probability sequence gives
$d_{\TV}(\mathcal L(Y),\mathcal L(Y+1))=\max_k\Pp(Y=k)\le C/\sqrt\lambda$.
Telescoping integer shifts, conditioning on $(W_*,B_*)$, and using $\lambda_1\asymp Nz$ show
\[
 d_{\TV}(\mathcal L(T),\Pois(a))
 \le\frac{C\E|W_*-B_*|}{\sqrt{\lambda_1}}\le C\sqrt z\to0.
\]
This proves the second assertion of \eqref{disc:TV} and completes the theorem.

\subsection{A fixed rate with a vanishing logarithmic gap}
The following rate satisfies the discrete conditions, but violates both the smooth interpolation assumptions of Section~\ref{sec:elastic} and the joint cutoff requirements stated below.
Let $N_1=4$ and define integers and positive exponents recursively by
\[
 \epsilon_k=N_k^{-4},\qquad
 N_{k+1}=\left\lceil N_k e^{N_k^4}\right\rceil.
\]
Set $b_1=1$ and
\[
 b_{k+1}=b_k(N_{k+1}/N_k)^{-\epsilon_k}.
\]
Define a continuous auxiliary rate by
\[
 g(x)=1\quad(1\le x\le N_1),\qquad
 g(x)=b_k(x/N_k)^{-\epsilon_k}
       \quad(N_k\le x\le N_{k+1}),
\]
and use only its integer values as the rate sequence.
The pieces agree at their endpoints.
Rounding in $N_{k+1}$ gives
\[
 \epsilon_k\log(N_{k+1}/N_k)=1+O(N_k^{-5}e^{-N_k^4}),
 \qquad b_k\asymp e^{-(k-1)}.
\]
Thus this is one fixed positive nonincreasing rate tending to zero.
Its logarithmic slopes never exceed $\epsilon_1<1/2$, so
$A_j\le C\log(j+1)$ and $jg_j\ge c j^{1-\epsilon_1}\to\infty$.

\begin{proposition}\label{disc:example}
This rate satisfies \eqref{disc:weight}--\eqref{disc:cut}.
It is not the restriction of a rate in the class \(\mathcal E\) defined in Section~\ref{sec:elastic}.
Moreover there is no sequence of cutoffs for which both
\[
 A_m-A_{h_m}\to\infty,\qquad
 \frac{w_{2h_m}}{m^3w_{h_m}^2}\to\infty
\]
hold.
\end{proposition}
\begin{proof}
The exact discrete summation identity is
\[
 D_j=\sum_{i=1}^{j-1}i(A_{i+1}-A_i).
\]
On a block, $A_{i+1}-A_i=\epsilon_k\log(1+1/i)$.
Since $1/2\le i\log(1+1/i)\le1$, the fast growth of the endpoints gives
\[
 c\epsilon_{k-1}N_k\le D_{N_k}\le C\epsilon_{k-1}N_k
 \qquad(k\to\infty).
\]
For example, the upper contribution before $N_{k-1}$ is at most
$N_{k-1}A_{N_{k-1}}=O(kN_{k-1})=o(\epsilon_{k-1}N_k)$.
The last half of the preceding block gives the lower bound.
For $N_k\le m<N_{k+1}$, it follows that
\begin{equation}\label{disc:Dblock}
 c\bigl(D_{N_k}+\epsilon_k(m-N_k)\bigr)
 \le D_m\le C\bigl(D_{N_k}+\epsilon_k(m-N_k)\bigr).
\end{equation}

For $N_k\le m\le N_k^8$, choose $h_m=\lfloor\sqrt{N_k}\rfloor$.
For all sufficiently large $k$, $h_m$ and $2h_m$ lie in the preceding block.
One has
\[
 \ell_m\ge c,\qquad
 B_{h_m}\ge c\epsilon_{k-1}\sqrt{N_k},\qquad
 \frac{D_m}{m}\le C(\epsilon_{k-1}+\epsilon_k)\to0.
\]
In fact $\epsilon_{k-1}\log N_k\to1$, so the first bound follows directly by integrating from $h_m$ to $N_k$.
The second bound follows by using $h_m/2\le i\le h_m$ in the definition of $B_{h_m}$.
It dominates $\log m\le8\log N_k$.
The adjacent-increment bound gives $mQ_m\le C\epsilon_{k-1}$, even when the interval straddles $N_k$.
Finally $\tau_m\ge c$ and $mg_m\to\infty$, so all conditions follow on this part of the block.

For $N_k^8<m<N_{k+1}$, choose $h_m=\lfloor m^{3/4}\rfloor$.
Now $h_m,2h_m,m$ lie in the current block for large $k$.
Therefore
\[
 \ell_m\asymp\epsilon_k\log m,\quad
 B_{h_m}\ge c\epsilon_k m^{3/4},\quad
 mQ_m\le C\epsilon_k,
\]
and \eqref{disc:Dblock} yields
\[
 \frac{D_m}{m\ell_m}
 \le C\left(\frac1{\log m}
       +\frac{\epsilon_{k-1}N_k^5}{m\log m}\right)\to0.
\]
The merge ratio is smallest, up to constants, at the beginning of this range, where
$\epsilon_km^{3/4}/\log m\ge cN_k^2/\log N_k\to\infty$.
The bound on $mQ_m/\tau_m$ is immediate.
Using $g_m\ge b_{k+1}\ge ce^{-k}$, the last condition follows from
\[
 \tau_m\sqrt{mg_m}
 \ge c\min\{1,\epsilon_k\log m\}\sqrt m\,e^{-k/2}
 \ge c(\log N_k)e^{-k/2}\to\infty.
\]
The harmless last lower bound uses the monotonicity in $m$ of both factors before the exponential.

These cutoffs satisfy $h_m\to\infty$ and $h_m=o(m)$.
To check the remaining uniform entropy condition, for $N_k\le j\le N_k^8$ use
$D_j\ge c\epsilon_{k-1}N_k$ and $\log j\le8\log N_k$.
For $j\ge N_k^8$ within this block use $D_j\ge c\epsilon_kj$ and the monotonicity of $j/\log j$.
Both give $D_j/\log(j+1)\to\infty$.

To see why a diverging logarithmic gap is impossible, consider
$m_k=\lfloor e^{N_k^2}\rfloor$, which lies strictly inside the $k$th block.
For $h\le N_k$,
\[
 B_h\le h A_{2h}\le CkN_k=o(\log m_k).
\]
Thus $w_{2h}/(m_k^3w_h^2)\to\infty$ forces $h>N_k$ eventually.
For any such $h\le m_k$,
\[
 A_{m_k}-A_h
 \le\epsilon_k\log(m_k/N_k)\le 2N_k^{-2}\to0.
\]
Thus the stronger merge bound cannot be combined with a diverging logarithmic gap along this subsequence.

Finally the two discrete increments at the block boundary have ratio
\[
 \frac{A_{N_k+1}-A_{N_k}}{A_{N_k}-A_{N_k-1}}
 =\frac{\epsilon_k\log(1+1/N_k)}
        {\epsilon_{k-1}\log(N_k/(N_k-1))}
 \longrightarrow0.
\]
For any positive smooth elasticity satisfying $xr'(x)/r(x)\to0$, its values on $[N_k-1,N_k+1]$ are uniformly asymptotic to each other.
The two integrals of $r(x)/x$ over these adjacent unit intervals would consequently have ratio tending to one.
They cannot equal the displayed increments.
Thus no $\mathcal E$ interpolation has these integer values.
\end{proof}

\section{Elastic rates and verification of the discrete hypotheses}\label{sec:elastic}
Let $\mathcal E$ consist of continuous functions $g:[0,\infty)\to(0,\infty)$ with $g=1$ on $[0,1]$, $g$ nonincreasing, $g(x)\to0$, and $g\in C^2((1,\infty))$, such that
\[
 r(x)=-xg'(x)/g(x)>0
 \quad\hbox{is bounded and nonincreasing},\qquad
 xr'(x)/r(x)\to0.
\]
Let $\mathcal G\subset\mathcal E$ impose in addition $xg(x)\to\infty$.
In this and the subsequent elastic applications, $g_j=g(j)$ and $h_L=\lceil(\log m_L)^3\rceil$.
The smooth function $g$ and the log-linear interpolation $\widehat g$ used in the discrete theorem are not identified.

\begin{lemma}\label{elastic:verification}
Every $g\in\mathcal G$ satisfies the hypotheses of Theorem~\ref{disc:main} with $h_m=\lceil(\log m)^3\rceil$.
For every $g\in\mathcal E$, the uniform weight estimates and superpolynomial macroscopic localization used in its proof remain valid, without assuming $mg(m)\to\infty$.
\end{lemma}
\begin{proof}
Bounded elasticity gives $A_j\le C\log(j+1)$.
For every $\varepsilon>0$, integration of
$-\varepsilon\le xr'(x)/r(x)\le0$ eventually gives
\[
 r(x)\ge c_\varepsilon x^{-\varepsilon},\qquad
 r(x)\le r(y)(y/x)^\varepsilon\quad(y\ge x\ge x_\varepsilon).
\]
Consequently $r(m/2)\le Cr(m)$ and
\[
 c m r(m)\le D_m\le C m r(m).
\]
For the lower bound use the first half of the sum defining $D_m$.
For the upper bound use
$D_m=\sum_{i=2}^m(i-1)(A_i-A_{i-1})\le\int_1^m r(x)\,dx$
and the preceding comparison with $\varepsilon=1/2$.
The same integration on a fixed proportion of $[1,2h]$ gives
$B_h\ge c h r(2h)$.
Thus $D_m/\log m\to\infty$ and $B_{h_m}/\log m\to\infty$.
Furthermore
\[
 \ell_m=\int_{h_m}^m r(x)\frac{dx}{x}
 \ge r(m)\log(m/h_m),\qquad
 D_m/(m\ell_m)\to0.
\]
The local increments satisfy $Q_m\le Cr(m)/m$.
Since $\tau_m$ is the smaller of $1$ and $\ell_m/4$, this gives $mQ_m/\tau_m\le C$.
For $g\in\mathcal G$, the limit of $r$ is strictly less than one: otherwise $g(x)\le x^{-1}$.
Hence $mg(m)\ge c m^\kappa$ for some $\kappa>0$.
The lower bound on $r(m)$ then yields $\tau_m\sqrt{mg(m)}\to\infty$.
These are all the discrete assumptions.
The weight and localization estimates in the proof of Theorem~\ref{disc:main} also apply to $g\in\mathcal E$ when the residual scale stays bounded.
The product mean is $O(Lg(m))=o(m)$, and $D_m/(m\ell_m)\to0$ is enough for the exponential tail bound.
\end{proof}

\begin{theorem}[Gaussian regime for smooth elastic rates]\label{thm:fixed-positive-density}
Let $g\in\mathcal G$ and $m_L/L\to\rho\in(0,\infty)$.
Put $h_L=\lceil(\log m_L)^3\rceil$ and $N=L-1$.
The equation
\[
 a_L=N\mu_{h_L}(g(m_L-a_L))
\]
has a unique solution in $[Lg(m_L)/2,2Lg(m_L)]$ eventually.
With $z_L=g(m_L-a_L)$ and $V_L=N\sigma_{h_L}^2(z_L)$, every conclusion of Theorem~\ref{disc:main} holds with this smooth-function centre and fugacity.
In particular $a_L\sim V_L\sim Lg(m_L)$, the entire residual vector has the product approximation, and all fixed normalized moments and the uniform lattice local limit hold.
\end{theorem}
\begin{proof}
First apply Lemma~\ref{elastic:verification} and Theorem~\ref{disc:main} to the sampled sequence.
Its centre, denoted $\widehat a_L$, uses $\widehat g$.
For $x\in[m_L/2,m_L+1]$, the unit-interval error satisfies
\[
 |\log g(x)-\log\widehat g(x)|\le C r(m_L)/m_L.
\]
Both fixed-point maps send $[Lg(m_L)/2,2Lg(m_L)]$ into itself and have Lipschitz constant $O(g(m_L))$.
The smooth map has derivative $N\sigma_h^2(g(m_L-a))r(m_L-a)/(m_L-a)$.
Using the uniform summability estimate of Lemma~\ref{disc:sum}, the two maps differ by at most $C g(m_L)r(m_L)$.
Contraction therefore gives
\[
 |a_L-\widehat a_L|\le C g(m_L)r(m_L)=o(1),\qquad
 N|z_L-\widehat z_L|\le C g(m_L)r(m_L)=o(1).
\]
The derivative formula
$\partial_z\pi_{h,z}(j)=(j-\mu_h(z))\pi_{h,z}(j)/z$
and the moment bound imply $\sum_j|\partial_z\pi_{h,z}(j)|\le C$.
The product laws thus differ by $o(1)$ in total variation.
Their variances differ by $o(1)$ as well, by differentiating the uniformly summable second-moment expansion.
The canonical normalized moments and local limit already proved with $\widehat a_L$ transfer because the centre difference is $o(1)$ and the variances have ratio tending to one.
No equality between the two interpolation conventions is assumed.
\end{proof}

\section{The three limits for the residual mass}
We now work in $\mathcal E$ as defined in Section~\ref{sec:elastic}, without assuming that $xg(x)\to\infty$.
The behavior of this product determines which limit applies.

\begin{theorem}[The residual regimes in the enlarged elastic class]\label{thm:elastic-phase-diagram}
Fix $g\in\mathcal E$ and $m_L/L\to\rho\in(0,\infty)$.
Let
\[
 \lambda_L=Lg(m_L).
\]
Exactly one of the following alternatives occurs:
\begin{enumerate}
\item
If $\lambda_L\to\infty$, the rate belongs to $\mathcal G$ and all conclusions of Theorem~\ref{thm:fixed-positive-density} apply.
\item
If $\lambda_L\to\theta\in(0,\infty)$, then
\[
 \mathcal L_{\PP_{L,m_L}}(R_{L,m_L})
       \longrightarrow\operatorname{Poisson}(\theta)
       \quad\hbox{in total variation}.
\]
Every fixed ordinary absolute moment converges to the corresponding Poisson moment.
In particular, the canonical mean and variance tend to $\theta$.
\item
If $\lambda_L\to0$, then
\[
 \PP_{L,m_L}(R_{L,m_L}=0)\longrightarrow1,
 \qquad
 \EE_{L,m_L}R_{L,m_L}^p\longrightarrow0
       \quad(p>0).
\]
\end{enumerate}
In the bounded-scale alternatives, putting $u_L=g(m_L)$ and $h_L=\lceil(\log m_L)^3\rceil$, one also has the full vector approximation
\[
 d_{\TV}\bigl(\mathcal L_{\PP_{L,m_L}}(\xi^{(L,m_L)}),
              \pi_{h_L,u_L}^{\otimes(L-1)}\bigr)
       \longrightarrow0.
\]
The uncorrected fugacity is sufficient in these bounded-scale alternatives.
\end{theorem}

\begin{proof}
Let $\alpha=\lim_{x\to\infty}r(x)$.
If $\alpha<1$, the earlier integration argument gives $xg(x)\geq c x^\kappa\to\infty$.
Since $m_L/L\to\rho$, this is equivalent to $\lambda_L\to\infty$.
If $\alpha\geq1$, monotonicity implies $r(x)\geq1$ for every $x>1$, and
\[
 (xg(x))'=g(x)(1-r(x))\leq0.
\]
Thus $xg(x)$ tends to a finite limit $c\in[0,1]$, and $\lambda_L\to c/\rho$.
If $\alpha>1$, this limit is zero.
These facts show that the alternatives are exhaustive.

The summability, merging, and partition-function localization proofs did not use the divergence of the residual scale.
For bounded $\lambda_L$, let $S_L$ be the sum of $L-1$ independent variables with law $\pi_{h_L,u_L}$.
Its mean is $O(Lu_L)=O(1)=o(m_L)$, so the same proof gives a superpolynomial exceptional probability.
Moreover, in this case $\alpha\geq1$, and
\[
 \log\frac{g(h_L)}{g(m_L)}
 \geq \log(m_L/h_L)\longrightarrow\infty.
\]
Every fixed exponential tilt $u_Le^t$ therefore lies below $g(h_L)$ eventually.
The uniform summability estimates imply, for each fixed $t>0$,
\[
 \EE e^{tS_L}
 =\left(\frac{F_{h_L}(u_Le^t)}{F_{h_L}(u_L)}\right)^{L-1}
 \leq \exp(C_t Lu_L)\leq C_t'.
\]

On the canonical localization event with a sufficiently small fixed fraction $\delta$, the exact conditional likelihood is
\[
 \frac{H_L(S_L)}{\EE H_L(S_L)},\qquad
 H_L(k)=
 \begin{cases}
 w_{m_L-k}u_L^{-k}/w_{m_L},&0\le k\le\lfloor\delta m_L\rfloor,\\
 0,&\text{otherwise}.
 \end{cases}
\]
For each fixed nonnegative integer \(k\), \(H_L(k)\to1\).
Indeed its logarithm is a sum of $k$ differences $\log g(m_L-j)-\log g(m_L)$, each tending to zero.
More quantitatively, with $Q_L=\sup_{m_L/2\leq x\leq m_L+1}|(\log g)'(x)|$,
\[
 0\leq\log H_L(k)\leq C Q_Lk^2
                    \leq C\delta(m_LQ_L)k
\]
on its support.
The quantity $m_LQ_L$ is bounded because $r$ is bounded.
Choose $\delta$ so that the last coefficient is at most $1/2$.
Then $H_L(k)\leq e^{k/2}$, including its zero values outside the cutoff.
The exponential product estimate gives
\[
 \EE[H_L(S_L)\mathbf1_{\{S_L>K\}}]
 \leq e^{-K/2}\EE e^{S_L}\leq Ce^{-K/2}.
\]
Combining this with convergence on each finite set yields $\EE|H_L(S_L)-1|\to0$.
The exact conditional identity and the superpolynomial localization therefore prove the full vector total variation approximation.

For one product variable $X_L$, the summability estimates give
\[
 \Pr(X_L\geq2)=O(u_L^2),\qquad
 \Pr(X_L=1)=u_L+O(u_L^2).
\]
Conditioning each coordinate on being at most one costs at most $O(Lu_L^2)=o(1)$ in total variation.
The conditioned coordinates are independent Bernoulli variables of parameter $u_L/(1+u_L)$.
Their sum converges in total variation to $\operatorname{Poisson}(\theta)$ when $\lambda_L\to\theta\geq0$, by the usual Bernoulli--Poisson coupling bound and convergence of the means.
Thus the canonical residual has the asserted total variation limit.

For every fixed $p>0$, the likelihood envelope and the product exponential estimate give uniform conditional moments of order $p+1$.
The exceptional contribution is at most $m_L^p$ times the superpolynomial exceptional probability, and tends to zero.
Uniform integrability therefore gives convergence of every fixed ordinary moment to its Poisson counterpart, including the zero limit when $\theta=0$.
Taking the first and second moments proves the mean and variance statement.
\end{proof}

For example, the rate $g(x)=x^{-1}$ for $x>1$ has a Poisson residual limit of mean $1/\rho$, whereas $g(x)=x^{-2}$ gives complete condensation.
These rates belong to $\mathcal E$ but not to the original Gaussian class $\mathcal G$.
Poisson and complete-condensation regimes also appear under the stated assumptions of \cite{JMP2000}.
Their inclusion here organizes the enlarged elastic class; no claim is made that those alternatives alone are new.

\section{The entire residual histogram and a compound Poisson approximation}
We may use one exact fixed-point fugacity in every regime, including the bounded-scale alternatives.
The following elementary observation justifies that choice.

\begin{lemma}[One exact centre in all regimes]\label{lem:all-elastic-fixed-point}
For every $g\in\mathcal E$ and $m_L/L\to\rho\in(0,\infty)$, the equation
\[
 a_L=(L-1)\mu_{h_L}(g(m_L-a_L))
\]
has a unique solution in $[Lg(m_L)/2,2Lg(m_L)]$ for all sufficiently large $L$.
Writing $u_L=g(m_L)$ and $z_L=g(m_L-a_L)$, one has
\[
 a_L\sim L u_L,\qquad z_L=u_L+O(u_L^2).
\]
The full residual-vector approximation holds with $\pi_{h_L,z_L}^{\otimes(L-1)}$ in all regimes.
\end{lemma}
\begin{proof}
The Gaussian regime has already been proved in Theorem~\ref{thm:fixed-positive-density}.
In the bounded-scale regime, $r(x)\ge1$ and $\log(g(h_L)/g(m_L))\to\infty$, so all candidate fugacities $g(m_L-a)$ lie below $g(h_L)$ for large $L$.
The fixed-point construction then uses only $u_L\to0$, the bounded ratio $L/m_L$, the summability estimates, and the bound on $r$.
Uniformly on the displayed interval, its map is
$Lu_L+O(Lu_L^2+u_L)$ and its derivative is $O(u_L)$.
The relative error is $O(u_L+L^{-1})$, so the same contraction proof works even when $Lu_L\to0$.
The near-rate estimate gives $z_L-u_L=O(u_L^2)$.

Only the bounded-scale regime needs a comparison with the uncorrected fugacity used earlier.
For $u_L\leq v\leq z_L$, which lies below $g(h_L)$ eventually,
\[
 \frac{d}{dv}\pi_{h_L,v}(j)
 =\frac{j-\mu_{h_L}(v)}v\,\pi_{h_L,v}(j).
\]
Consequently,
\[
 \sum_j\left|\frac{d}{dv}\pi_{h_L,v}(j)\right|
 \leq\frac{2\mu_{h_L}(v)}v\leq C.
\]
The product coupling bound gives
\[
 d_{\mathrm{TV}}\bigl(\pi_{h_L,u_L}^{\otimes(L-1)},
                      \pi_{h_L,z_L}^{\otimes(L-1)}\bigr)
 \leq C(L-1)|z_L-u_L|
 \leq C L u_L^2\longrightarrow0
\]
when $Lu_L$ is bounded.
This transfers the previously proved vector approximation to $z_L$.
\end{proof}

From now on $z_L$ is this exact fixed-point fugacity, $V_L=N\sigma_{h_L}^2(z_L)$, and we write
\[
 N=L-1,\qquad h=h_L,\qquad
 \pi_{L,j}=\pi_{h,z_L}(j),\qquad
 \lambda_{L,j}=N\pi_{L,j}\quad(1\leq j<h).
\]
Let $C_{L,j}$ be the number of coordinates of the residual vector $\xi^{(L,m_L)}$ whose occupancy equals $j$.
Thus $R_{L,m_L}=\sum_{j\geq1}jC_{L,j}$ exactly.
The histogram concerns the residual sites; the deleted giant is not counted.

We use the following comparison for a sum of rare indicators.
\[
 d_{\mathrm{TV}}(\operatorname{Bin}(N,p),\operatorname{Poisson}(Np))\leq(1-e^{-Np})p
\]
follows from the standard Poisson-approximation estimate of \cite{BH1984}.
We include an elementary proof of the convergence needed here.
\begin{lemma}[A sparse-binomial comparison]\label{lem:sparse-binomial-poisson}
If $p_L\to0$ and $N_L$ are positive integers, then
\[
 d_{\mathrm{TV}}\bigl(\operatorname{Bin}(N_L,p_L),
                      \operatorname{Poisson}(N_Lp_L)\bigr)
       \longrightarrow0.
\]
No boundedness assumption on $N_Lp_L$ is needed.
\end{lemma}
\begin{proof}
Put $\Lambda_L=N_Lp_L$.
On any subsequence where $\Lambda_L$ is bounded, couple each Bernoulli variable to an independent Poisson variable of mean $p_L$.
For a single pair, the total variation distance is
$p_L(1-e^{-p_L})\leq p_L^2$.
The product coupling and summation therefore give a bound
$N_Lp_L^2=\Lambda_Lp_L\to0$.

On a subsequence where $\Lambda_L\to\infty$, both sums have a uniform local Gaussian limit with centre $\Lambda_L$ and scale $\sqrt{\Lambda_L}$.
Here is a direct verification of the needed local assertion.
For the binomial characteristic function,
\[
 |1-p_L+p_Le^{it}|^{N_L}
 \leq\exp\{-N_Lp_L(1-p_L)(1-\cos t)\}.
\]
For the Poisson characteristic function, the modulus is
$\exp\{-\Lambda_L(1-\cos t)\}$.
After replacing $t$ by $u/\sqrt{\Lambda_L}$, both are bounded by $e^{-cu^2}$ on the Fourier interval for all large $L$.
Their centred characteristic functions converge pointwise to $e^{-u^2/2}$ by Taylor expansion, since $p_L\to0$.
Dominated convergence and Fourier inversion consequently give the two uniform local limits.
On $|k-\Lambda_L|\leq T\sqrt{\Lambda_L}$, summing their local differences gives a quantity tending to zero for every fixed $T$.
Both laws have mean $\Lambda_L$ and variance at most $\Lambda_L$, so the sum of their probabilities outside this interval is at most $2/T^2$.
Taking $L\to\infty$ and then $T\to\infty$ proves the total variation convergence on this subsequence.
Every sequence has a further subsequence on which $\Lambda_L$ is bounded or tends to infinity, proving the lemma.
\end{proof}

\begin{theorem}[Independent Poisson approximation of all residual occupancy counts]\label{thm:full-residual-histogram}
Let $g\in\mathcal E$ and $m_L/L\to\rho\in(0,\infty)$.
With the fugacity choice specified above, let $Y_{L,j}$, $1\leq j<h_L$, be independent Poisson random variables of means $\lambda_{L,j}$, and put $Y_{L,j}=0$ for $j\geq h_L$.
Then
\[
 d_{\mathrm{TV}}\left(
       \mathcal L((C_{L,j})_{j\geq1}),
       \mathcal L((Y_{L,j})_{j\geq1})\right)\longrightarrow0.
\]
In particular, with
\[
 T_L=\sum_{j=1}^{h_L-1}jY_{L,j},
\]
one has
\[
 d_{\mathrm{TV}}\bigl(\mathcal L(R_{L,m_L}),\mathcal L(T_L)\bigr)
       \longrightarrow0.
\]
The approximating variable $T_L$ has a compound Poisson law.
Its exact mean and variance in all regimes are
\[
 \EE T_L=N\mu_{h_L}(z_L)=a_L,\qquad
 \Var(T_L)=N\EE_{\pi_{h_L,z_L}}X^2
          =V_L+N\mu_{h_L}(z_L)^2\sim V_L.
\]
\end{theorem}
\begin{proof}
The preceding theorems give total variation approximation of the whole residual vector by $N$ independent variables of law $\pi_{h_L,z_L}$.
Applying the histogram map preserves this approximation, including the coordinates indexed by $j\geq h_L$.

For the product histogram put $p_L=1-\pi_{L,0}$.
The number of positive coordinates is $\operatorname{Bin}(N,p_L)$.
Conditional on that number being $k$, the positive histogram has the multinomial law with $k$ trials and category probabilities $\pi_{L,j}/p_L$, $1\leq j<h_L$.
The sum of the independent Poisson variables $Y_{L,j}$ is $\operatorname{Poisson}(Np_L)$.
Conditional on this sum being $k$, their joint law is the same multinomial law.
Thus the two histograms are obtained from their respective totals by one and the same Markov kernel.
Their total variation distance is at most the distance between those totals.
In fact equality holds, since taking the sum of the histogram recovers the total.
Now $p_L=z_L+O(z_L^2)\to0$, so Lemma~\ref{lem:sparse-binomial-poisson} applies.
This argument is independent of the growing number of categories.

The map $(c_j)_{j\geq1}\mapsto\sum_{j\geq1}jc_j$ gives the compound Poisson approximation.
Independence yields its displayed mean and variance.
Finally $N\mu_{h_L}(z_L)^2/V_L\sim z_L\to0$ in every regime.
In the Gaussian regime, $V_L\sim Lg(m_L)\to\infty$.
\end{proof}

\begin{corollary}[The complete fixed-bin fluctuation hierarchy]\label{cor:fixed-bin-hierarchy}
Put $\alpha=\lim_{x\to\infty}r(x)$.
For every fixed integer $j\geq1$,
\[
 \lambda_{L,j}\sim Lw_jg(m_L)^j.
\]
The following alternatives hold:
\begin{enumerate}
\item
If $j\alpha<1$, then $\lambda_{L,j}\to\infty$ and
\[
 \frac{C_{L,j}-\lambda_{L,j}}{\sqrt{\lambda_{L,j}}}
       \Rightarrow\mathcal N(0,1).
\]
\item
If $j\alpha>1$, then $C_{L,j}\to0$ in probability.
\item
If \(j\alpha=1\), then \(x\mapsto x^{1/j}g(x)\) is nonincreasing for \(x\ge1\) and has a limit \(c_j\in[0,1]\), and
\[
 C_{L,j}\Rightarrow
       \operatorname{Poisson}(w_jc_j^j/\rho).
\]
The zero parameter denotes the point mass at zero.
\end{enumerate}
For every finite collection of bins, the limits obtained with these normalizations are jointly independent.
In particular, when $\alpha=0$, every fixed positive occupancy bin has a Gaussian fluctuation after centring at its exact $\lambda_{L,j}$ and dividing by its square root.
\end{corollary}
\begin{proof}
For fixed $j$, eventually $j<h_L$, and $F_{h_L}(z_L)\to1$ and $z_L/g(m_L)\to1$.
Thus
\[
 \lambda_{L,j}
 \sim \frac{L}{m_L}w_j
                 \bigl(m_L^{1/j}g(m_L)\bigr)^j.
\]
If $j\alpha<1$, choose $\alpha_1\in(\alpha,1/j)$.
Eventually $r(x)\leq\alpha_1$, so integration gives
$x^{1/j}g(x)\geq c x^{1/j-\alpha_1}\to\infty$.
If $j\alpha>1$, then $r(x)\geq\alpha>1/j$ and
$x^{1/j}g(x)\leq x^{1/j-\alpha}\to0$.
If $j\alpha=1$, its logarithmic derivative is $(1/j-r(x))/x\leq0$, giving the finite limit $c_j$.
These facts establish the limits of the exact Poisson parameters.
Theorem~\ref{thm:full-residual-histogram}, followed by the usual Gaussian limit for a Poisson variable whose mean diverges, proves the assertions.
For completeness, that Gaussian limit follows by expanding
$\exp\{\lambda(e^{it/\sqrt\lambda}-1-it/\sqrt\lambda)\}$.
Independence of the approximating Poisson variables proves joint independence for every finite collection of bins.
\end{proof}

The leading equivalent $Lw_jg(m_L)^j$ is not automatically an accurate Gaussian-scale centre for a diverging bin.
The corollary uses the exact parameter $\lambda_{L,j}$ for that reason.
Nor does total variation approximation alone identify the actual canonical mean of each bin to its fluctuation scale.
No unimodality of the compound Poisson approximation or of the finite canonical distribution is claimed.

\section{An ordinary moving-parameter Poisson approximation}
We next sum the histogram with occupancy as the weight.
The contribution of occupancies of size at least two may be nonnegligible in the mean, so we retain it in the Poisson parameter.

\begin{theorem}[Poisson approximation of the residual mass in every regime]\label{thm:moving-residual-poisson}
For every $g\in\mathcal E$ and $m_L/L\to\rho\in(0,\infty)$, use the exact fixed point of Lemma~\ref{lem:all-elastic-fixed-point}.
Then
\[
 d_{\mathrm{TV}}\bigl(\mathcal L_{\PP_{L,m_L}}(R_{L,m_L}),
                      \operatorname{Poisson}(a_L)\bigr)
       \longrightarrow0.
\]
The Poisson parameter is allowed to tend to zero, to a finite positive limit, or to infinity.
This assertion alone does not replace the separate proofs of canonical moment convergence or the uniform local Gaussian limit.
\end{theorem}
\begin{proof}
Use the independent Poisson histogram from Theorem~\ref{thm:full-residual-histogram}.
Write
\[
 T_L=Y_{L,1}+W_L,\qquad
 W_L=\sum_{j=2}^{h_L-1}jY_{L,j}.
\]
Let $B_L$ be an independent Poisson variable of mean $\EE W_L$, independent of the entire histogram.
Then $Y_{L,1}+B_L$ is Poisson with mean
\[
 \lambda_{L,1}+\EE W_L
 =N\mu_{h_L}(z_L)=a_L.
\]
Uniform summability with $b=2$ gives
\[
 \Var(W_L)+\EE W_L
 =\sum_{j=2}^{h_L-1}(j^2+j)\lambda_{L,j}
 \leq C N z_L^2.
\]
Since $W_L$ and $B_L$ are independent and have the same mean,
\[
 \EE|W_L-B_L|
 \leq\sqrt{\Var(W_L)+\Var(B_L)}
 \leq C\sqrt{N z_L^2}.
\]

For a Poisson variable $Y$ of mean $\lambda>0$,
\[
 d_{\mathrm{TV}}(\mathcal L(Y),\mathcal L(Y+1))
       =\max_k\Pr(Y=k)\leq C/\sqrt{\lambda}.
\]
The equality follows by summing the first differences of its unimodal probability sequence.
For $\lambda\geq2$, the bound follows from the elementary factorial estimate
$k!\geq c\sqrt{k}(k/e)^k$ at $k=\lfloor\lambda\rfloor$, using
$k\log(\lambda/k)\leq\lambda-k$.
For $0<\lambda<2$, it follows by increasing the absolute constant.
The triangle inequality therefore gives
\[
 d_{\mathrm{TV}}(\mathcal L(Y+k),\mathcal L(Y+\ell))
       \leq C|k-\ell|/\sqrt{\lambda}
\]
for nonnegative integers $k,\ell$.

Condition on $(W_L,B_L)$ and use this bound for $Y_{L,1}$.
Since $\lambda_{L,1}=Nz_L/F_{h_L}(z_L)\asymp Nz_L$,
\[
 d_{\mathrm{TV}}(\mathcal L(T_L),\operatorname{Poisson}(a_L))
 \leq \frac{C\EE|W_L-B_L|}{\sqrt{\lambda_{L,1}}}
 \leq C\sqrt{z_L}\longrightarrow0.
\]
This estimate is valid even when $\lambda_{L,1}\to0$.
The residual-to-compound approximation proves the theorem.
\end{proof}

The moving Poisson law gives a single approximating family for all three residual regimes.
The choice of parameter is governed by its accuracy at the Poisson scale.
For \(a,b\ge0\), the sum of the products of the square roots of the two Poisson mass functions is \(A=\exp(-(\sqrt a-\sqrt b)^2/2)\).
The inequalities \(1-A\le d_{\TV}(\Pois(a),\Pois(b))\le\sqrt{1-A^2}\) follow by bounding the pointwise minimum by the geometric mean and by Cauchy--Schwarz, respectively.
Thus a parameter \(b_L\ge0\) may replace \(a_L\) if and only if \(|\sqrt{a_L}-\sqrt{b_L}|\to0\).
When \(a_L\to\infty\), this condition is equivalent to \(b_L-a_L=o(\sqrt{a_L})\); in particular, the actual mean is admissible under the moment conclusions of Theorem~\ref{disc:main}.

\section{The second largest cluster}
The full histogram also determines the second largest occupancy, including its integer threshold transitions.

\begin{theorem}\label{thm:second-largest-classification}
Under the assumptions and notation of Theorem~\ref{thm:full-residual-histogram},
\[
 \sup_{k\geq1,\ k\in\mathbb Z}
 \left|\PP_{L,m_L}(M_{L,m_L}^{(2)}<k)
       -\exp\!\left(-\sum_{j=k}^{h_L-1}\lambda_{L,j}\right)\right|
       \longrightarrow0,
\]
where an empty sum equals zero.
Put $\alpha=\lim_{x\to\infty}r(x)$.
\begin{enumerate}
\item
If $\alpha>0$ and $1/\alpha$ is not an integer, then
\[
 M_{L,m_L}^{(2)}\xrightarrow{\PP}\lfloor1/\alpha\rfloor.
\]
This includes the value zero when $\alpha>1$.
\item
If $\alpha=1/K$ for a positive integer $K$, let
$c_K=\lim_{x\to\infty}x^{1/K}g(x)$ and
$\Lambda_K=w_Kc_K^K/\rho$.
Then
\[
 \PP_{L,m_L}\bigl(M_{L,m_L}^{(2)}\in\{K-1,K\}\bigr)\longrightarrow1,
\]
and
\[
 \PP_{L,m_L}(M_{L,m_L}^{(2)}=K-1)\longrightarrow e^{-\Lambda_K},
 \qquad
 \PP_{L,m_L}(M_{L,m_L}^{(2)}=K)\longrightarrow1-e^{-\Lambda_K}.
\]
\item
If $\alpha=0$, then $M_{L,m_L}^{(2)}\to\infty$ in probability.
\end{enumerate}
\end{theorem}
\begin{proof}
The maximum of the residual vector is exactly the second largest occupancy of the original configuration, even when maxima are tied.
Thus $\{M_{L,m_L}^{(2)}<k\}$ is the histogram event that every count with index at least $k$ vanishes.
For the independent Poisson histogram its probability is the displayed exponential.
Total variation convergence bounds the error uniformly over these events.

For every fixed positive integer $q$, summability gives
\[
 \sum_{j=q}^{h_L-1}\lambda_{L,j}\leq C_q N z_L^q.
\]
Suppose first that $K=\lfloor1/\alpha\rfloor\geq1$ and $1/\alpha$ is not an integer.
The fixed-bin hierarchy gives $\lambda_{L,K}\to\infty$.
Since $(K+1)\alpha>1$, the last tail bound tends to zero for $q=K+1$.
The second largest occupancy is therefore $K$ with probability tending to one.
If $\alpha>1$, the same tail bound with $q=1$ gives convergence to zero.

At the critical value $\alpha=1/K$, the hierarchy gives
$\lambda_{L,K}\to\Lambda_K$, while the tail with $q=K+1$ vanishes.
For $K\geq2$, the count at $K-1$ diverges in probability because $\lambda_{L,K-1}\to\infty$.
For $K=1$, zero is the automatic lower bound for the second largest occupancy.
These facts and the uniform histogram formula yield the two limiting probabilities.
Finally, if $\alpha=0$, every fixed-bin parameter tends to infinity.
For each fixed integer $q$, the probability that the count at $q$ is zero tends to zero.
Hence the second largest occupancy exceeds every fixed bound with probability tending to one.
\end{proof}

\section{A general second-order expansion of the Gaussian centre}
\begin{proposition}\label{prop:general-second-centre}
Under Theorem~\ref{thm:fixed-positive-density}, put $\alpha=\lim_{x\to\infty}r(x)$ and $u_L=g(m_L)$.
Then
\[
 a_L=Lu_L+
       \left(\frac{2}{g(2)}-1+\frac{\alpha}{\rho}\right)
           Lu_L^2+o(Lu_L^2).
\]
The Gaussian limit continues to use the exact fixed point unless the error of a chosen explicit expansion is separately shown to be $o(\sqrt{Lg(m_L)})$.
\end{proposition}
\begin{proof}
The summability bound with third-order remainder gives, uniformly at the allowed fugacities,
\[
 F_h(z)=1+z+w_2z^2+O(z^3),\qquad
 \mu_h(z)=z+(2w_2-1)z^2+O(z^3).
\]
Here $w_2=1/g(2)$.
Since $a_L=o(m_L)$, the logarithmic derivative assumption gives
$r(m_L-a_L)/r(m_L)\to1$.
More explicitly,
\[
 \left|\log\frac{r(m_L-a_L)}{r(m_L)}\right|
 \leq
 \sup_{m_L-a_L\leq x\leq m_L}
       \left|\frac{xr'(x)}{r(x)}\right|
       \log\frac{m_L}{m_L-a_L}\longrightarrow0.
\]
Consequently,
\[
 \log\frac{z_L}{u_L}
 =\int_{m_L-a_L}^{m_L}\frac{r(x)}x\,dx
 =r(m_L)\frac{a_L}{m_L}(1+o(1))
 =\left(\frac{\alpha}{\rho}+o(1)\right)u_L.
\]
This also covers $\alpha=0$.
Taylor expansion of the exponential yields
\[
 z_L=u_L+\left(\frac{\alpha}{\rho}+o(1)\right)u_L^2.
\]
Substituting into $a_L=(L-1)\mu_{h_L}(z_L)$ proves the asserted formula.
The replacement of $L-1$ by $L$ contributes $O(u_L)=o(Lu_L^2)$ because $Lu_L\to\infty$.
\end{proof}
\begin{corollary}[Threshold for leading-order centring]\label{cor:naive}
At density one, let \(g\in\mathcal G\), \(u_n=g(n)\), and \(R_n=R_{n,n}\).
Then
\[
 \frac{R_n-nu_n}{\sqrt{nu_n}}\Rightarrow\mathcal N(0,1)
 \quad\Longleftrightarrow\quad nu_n^3\longrightarrow0 .
\]
\end{corollary}
\begin{proof}
Theorem~\ref{thm:fixed-positive-density} gives a standard normal limit when the statistic is centred at \(a_n\) and divided by \(\sqrt{nu_n}\).
By Proposition~\ref{prop:general-second-centre} the change of centre adds
\[
 \frac{a_n-nu_n}{\sqrt{nu_n}}
 =\left(\frac{2}{g(2)}-1+\alpha+o(1)\right)\sqrt{nu_n^3}.
\]
The limiting coefficient is strictly positive.
If \(nu_n^3\) does not tend to zero, a subsequence gives a positive limiting shift or divergence to \(+\infty\); neither yields a standard normal limit.
If it tends to zero, the assertion follows from Slutsky's theorem.
\end{proof}
For \(g(n)=n^{-\alpha}\), \(0<\alpha<1\), the uncorrected statistic thus has a standard normal limit if \(\alpha>1/3\), a shifted normal limit if \(\alpha=1/3\), and diverges to \(+\infty\) in probability if \(\alpha<1/3\).

\section{Logarithmic rates and the necessary centring correction}
For this density-one example and the finite-size example below, set $L=m=n$, $\PP_n=\PP_{n,n}$, $R_n=R_{n,n}$, and write $a_n$, $z_n$, and $h_n$ for the corresponding indexed quantities.
\label{sec:zrp-logarithmic-centre}
Fix $b>0$ and let $u_n=g(n)=(1+\log n)^{-b}$.
Theorem~\ref{thm:fixed-positive-density} already proves all the Gaussian and moment assertions for this rate.
The following calculation explains why its exact centre cannot be replaced by the law-of-large-numbers centre.
\begin{proposition}\label{logcorrection}
Set $c_2=2w_2-1=2/g(2)-1>0$.
For the fixed-point centre of Theorem~\ref{thm:fixed-positive-density},
\begin{equation}\label{logcentreexpansion}
 a_n=nu_n+c_2nu_n^2+
 O\!\left(nu_n^3+\frac{nu_n^2}{\log n}+u_n\right).
\end{equation}
Consequently
\[
 \frac{a_n-ng(n)}{\sqrt{ng(n)}}
 \sim c_2\sqrt n\,g(n)^{3/2}\longrightarrow\infty,
\]
and $(R_n-ng(n))/\sqrt{ng(n)}\to+\infty$ in probability.
The expansion is not asserted to have an error smaller than the Gaussian scale.
\end{proposition}
\begin{proof}
Apply Lemma~\ref{disc:sum} to the tail beginning at index three, to obtain uniformly at the relevant fugacities
\[
 F_{h_n}(z)=1+z+w_2z^2+O(z^3),\qquad
 \mu_{h_n}(z)=z+(2w_2-1)z^2+O(z^3).
\]
For $0\le a\le Cnu_n$,
\[
 0\le\log\frac{g(n-a)}{g(n)}
 =\int_{n-a}^n\frac{b\,dx}{x(1+\log x)}
 =O(u_n/\log n).
\]
Thus $z_n=u_n+O(u_n^2/\log n)$.
Substitution into $a_n=(n-1)\{z_n+c_2z_n^2+O(z_n^3)\}$ proves \eqref{logcentreexpansion}.
All its error terms are $o(nu_n^2)$, and $\sqrt n\,u_n^{3/2}\to\infty$.
The last probability assertion follows by adding this deterministic diverging shift to the tight centred Gaussian variable.
\end{proof}

\section{A nonunimodal law at five sites}
A sequence $(p_0,\ldots,p_{n-1})$ is called unimodal if there is an index $j$ such that
\[
 p_0\le\cdots\le p_j\ge p_{j+1}\ge\cdots\ge p_{n-1}.
\]
In particular, strict inequalities $p_0>p_1<p_2$ exclude unimodality, including unimodality with a plateau.

We count configurations by imposing an upper bound on every occupancy, so that tied maxima require no separate convention.
With $G_m(z)=\sum_{j=0}^m w_jz^j$, one has
\begin{equation}\label{pmf}
 Z_{n,n}\PP_n\{R_n=k\}
 =[z^n]\bigl(G_{n-k}(z)^n-G_{n-k-1}(z)^n\bigr),
 \qquad 0\le k\le n-1.
\end{equation}
Indeed, the two coefficient extractions count configurations with maximum at most $n-k$ and at most $n-k-1$, respectively.
Their difference counts each configuration with maximum exactly $n-k$ once, regardless of ties.

\begin{theorem}\label{counterexample}
Set $\alpha=19/22$ and define
\[
 g(x)=\begin{cases}1,&0\le x\le1,\\ x^{-\alpha},&x>1.\end{cases}
\]
This rate belongs to $\mathcal G$.
For five sites and five particles, the probabilities $p_k=\PP_5\{R_5=k\}$ satisfy
\begin{equation}\label{shape}
 p_0>p_1<p_2>p_3>p_4.
\end{equation}
Thus the finite-size residual distribution is not unimodal.
\end{theorem}
\begin{proof}
The rate has $r(x)=\alpha$ and $xr'(x)/r(x)=0$ for every $x>1$.
Moreover $ng(n)=n^{3/22}\to\infty$, so every defining condition of $\mathcal G$ holds.
The weights are $w_k=(k!)^{\alpha}$.

Let $A_k=Z_{5,5}p_k$.
Listing the possible occupancy partitions gives the exact table
\[
\begin{array}{c|c|c}
 k&\text{nonzero occupancies}&A_k\\ \hline
 0&(5)&5w_5\\
 1&(4,1)&20w_4\\
 2&(3,1,1),\ (3,2)&30w_3+20w_3w_2\\
 3&(2,1,1,1),\ (2,2,1)&20w_2+30w_2^2\\
 4&(1,1,1,1,1)&1
\end{array}
\]
For example, $(3,1,1)$ has $5\binom42=30$ placements and $(2,2,1)$ has $5\binom42=30$ placements.
The latter count includes the tied maxima without choosing one of them as a distinguished largest coordinate.
The normalizing constant is $Z_{5,5}=\sum_{k=0}^4A_k>0$.

First,
\[
 \frac{A_0}{A_1}=\frac{5^{\alpha}}4>1,
\]
because raising the last inequality to the positive power $22$ reduces it to
\begin{equation}\label{firstinteger}
 5^{19}-4^{22}=1481300283709>0.
\end{equation}
Next put $x=2^{19/22}$.
Since $w_2=x$ and $g(4)=x^{-2}$,
\[
 \frac{A_2}{A_1}
 =\bigl(\tfrac32+w_2\bigr)g(4)
 =\frac{\tfrac32+x}{x^2}.
\]
The exact integer inequality
\begin{equation}\label{secondinteger}
 91^{22}-2^{19}50^{22}
 =57715249685059365095784756336096391283081>0
\end{equation}
gives $1<x<91/50$.
The polynomial $q(x)=x^2-x-3/2$ is strictly increasing for $x\ge1$, and
\[
 q(91/50)=-\frac{19}{2500}<0.
\]
Consequently $q(x)<0$ and $A_2>A_1$.
Equations \eqref{firstinteger}--\eqref{secondinteger} already prove the strict trough and hence nonunimodality.

For completeness, the remaining inequalities in \eqref{shape} follow from coarse exact bounds.
Since $\alpha>4/5$ and $6^4>4^5$, one has $w_3=6^{\alpha}>4$.
Also $1<w_2<2$, and therefore
\[
 A_2=10w_3(3+2w_2)>200,
 \qquad A_3=30w_2^2+20w_2<160,
 \qquad A_3>50>A_4.
\]
Dividing by the same positive normalizing constant proves \eqref{shape}.
\end{proof}

The theorem disproves the assertion that all finite-size residual laws are unimodal throughout $\mathcal G$.
It does not settle eventual exact unimodality for a fixed rate, or an asymptotic multiple-peak question for logarithmic rates.
The five-site computation is consistent with the uniform local Gaussian limit.

\section{Global modes and strict log-concavity near the centre}
Here a mode is a global maximizer of the mass function.
The local limit locates every mode on the Gaussian scale.
To determine how many integers can attain the maximum, we also estimate first and second differences.

\begin{theorem}[Every mode is asymptotically central]\label{thm:all-mode-location}
Under Theorem~\ref{thm:fixed-positive-density}, put
\[
 p_L(k)=\PP_{L,m_L}(R_{L,m_L}=k),\qquad
 \mathcal M_L=\operatorname*{arg\,max}_{k\in\mathbb Z}p_L(k).
\]
Then
\[
 \sup_{k\in\mathcal M_L}\frac{|k-a_L|}{\sqrt{V_L}}\longrightarrow0,
 \qquad
 \sqrt{V_L}\max_kp_L(k)\longrightarrow\varphi(0).
\]
For each fixed $\eta>0$,
\[
 \sqrt{V_L}\sup_{|k-a_L|\geq\eta\sqrt{V_L}}p_L(k)
       \longrightarrow\varphi(\eta),
\]
and hence
\[
 \sqrt{V_L}\left[
       \max_kp_L(k)
       -\sup_{|k-a_L|\geq\eta\sqrt{V_L}}p_L(k)\right]
       \longrightarrow\varphi(0)-\varphi(\eta)>0.
\]
In particular, any sequence $k_L$ satisfying
\[
 \sqrt{V_L}\bigl(\max_kp_L(k)-p_L(k_L)\bigr)\longrightarrow0
\]
also satisfies $(k_L-a_L)/\sqrt{V_L}\to0$.
The centre and scale in these statements can be replaced by the actual mean and standard deviation.
\end{theorem}

\begin{proof}
Choose an integer $j_L$ nearest to $a_L$.
The uniform local limit gives $\sqrt{V_L}p_L(j_L)\to\varphi(0)$, while its uniform upper bound gives $\sqrt{V_L}\max_kp_L(k)\leq\varphi(0)+o(1)$.
If a mode had $|k-a_L|\geq\eta\sqrt{V_L}$ along a subsequence, the same uniform approximation would give a limiting upper bound $\varphi(\eta)<\varphi(0)$, contradicting maximality.
This proves the first two conclusions uniformly over all modes.
The uniform local limit bounds the exterior supremum from above by $\varphi(\eta)+o(1)$.
For the reverse bound, use $k_L=\lceil a_L+\eta\sqrt{V_L}\rceil$.
Its standardized value tends to $\eta$, and it is in the physical range for large $L$ because $a_L\gg\sqrt{V_L}$ and $a_L=o(m_L)$.
This proves the exterior supremum limit and the displayed positive gap.
The same argument proves the assertion about asymptotic maximizers.
Finally, the actual mean differs from $a_L$ by $o(\sqrt{V_L})$ and the actual variance is asymptotic to $V_L$.
\end{proof}

\begin{theorem}[Strict log-concavity on the Gaussian scale]\label{thm:local-logconcavity}
Under the hypotheses of Theorem~\ref{disc:main}, write \(p_k=\PP_{L,m}(R=k)\) and \(x_k=(k-a_L)/\sqrt{V_L}\).
For every fixed \(T>0\),
\[
 \sup_{|x_k|\le T}\left|V_L^2(p_k^2-p_{k-1}p_{k+1})-\varphi(x_k)^2\right|\longrightarrow0.
\]
Consequently the mass function is strictly log-concave on every fixed Gaussian window for all sufficiently large \(L\), and its global maximizers consist of a single integer or two adjacent integers.
\end{theorem}
\begin{proof}
For clarity write \(a=a_L\) and \(V=V_L\), and let \(b_k=\PP(S=k)\) be the product-law probabilities used in the proof of Theorem~\ref{disc:main}.
Set \(\Delta_+ b_k=b_{k+1}-b_k\), \(\Delta_- b_k=b_k-b_{k-1}\) and \(\Delta^2 b_k=b_{k+1}-2b_k+b_{k-1}\).
In the scaled Fourier inversion formula the first differences have multipliers \(\sqrt V(e^{-iv/\sqrt V}-1)\) and \(\sqrt V(1-e^{iv/\sqrt V})\), and the second difference has multiplier \(2V(\cos(v/\sqrt V)-1)\).
Their absolute values are bounded by \(|v|,|v|,v^2\), respectively.
The Gaussian majorant proved above and dominated convergence therefore give, uniformly in the integer \(k\),
\[
 \sqrt V b_k=\varphi(x_k)+o(1),\qquad
 V\Delta_\pm b_k=\varphi'(x_k)+o(1),\qquad
 V^{3/2}\Delta^2b_k=\varphi''(x_k)+o(1).
\]
The discrete identity \(b_k^2-b_{k-1}b_{k+1}=\Delta_+ b_k\Delta_-b_k-b_k\Delta^2 b_k\) and the Gaussian identity \((\varphi')^2-\varphi\varphi''=\varphi^2\) now give the required limit for \(b_k\).

The conditional probabilities are \(q_k=H(k)b_k/\EE H(S)\).
In a fixed Gaussian window the indices \(k-1,k,k+1\) lie in the cutoff for all large \(L\), and \(H(k)=1+o(1)\) uniformly there.
Moreover \(H(k-1)H(k+1)/H(k)^2=g_{m-k}/g_{m-k+1}\in[1,e^{Q_m}]\).
Since \(b_{k\pm1}=O(V^{-1/2})\), replacing that ratio by one in the normalized determinant costs \(O(VQ_m)=o(1)\).
This gives the limit for \(q_k\).
The unconditional law has \(\|p-q\|_\infty\le\PP_{L,m}(\mathcal A^c)\), so its normalized determinant differs by at most \(4V^2\PP_{L,m}(\mathcal A^c)=o(1)\).

The limiting determinant has a positive lower bound on each fixed Gaussian window.
The determinants are therefore positive there for all sufficiently large $L$.
The uniform local limit places all global maximizers in the interior of such a window for large \(L\).
The adjacent probability ratios strictly decrease there, so at most two, necessarily adjacent, integers can maximize the mass.
\end{proof}
The argument does not rule out smaller local maxima in the tails.

\section*{Statements and Declarations}
\begin{itemize}
	\item \textbf{Data availability.} No research datasets were generated or analysed for this theoretical study.
	\item \textbf{Funding.} The author received no funding for this work.
	\item \textbf{Competing interests.} The author declares no competing interests.
\end{itemize}

\section*{Declaration of generative AI and AI-assisted technologies in the manuscript preparation process}
During the preparation of this work, the author used OpenAI's ChatGPT to help develop and check intermediate steps in the mathematical arguments and to revise the exposition.
The author formulated the principal ideas and the overall proof strategy.
The author reviewed and edited the AI-assisted material and takes full responsibility for the content of the published article.

\end{document}